\documentclass[11pt]{article}
\usepackage[letterpaper]{geometry}
\usepackage{amsmath,amssymb,amsfonts}
\usepackage{xcolor}
\usepackage{listings}
\usepackage{tikz}
\usepackage{float}
\usepackage{graphicx}
\usepackage{booktabs,tabularx,pdflscape}
\usepackage[hidelinks]{hyperref}
\usepackage{xurl}
\usepackage{etoolbox}
\AtBeginEnvironment{thebibliography}{\raggedright}

\definecolor{oplkeyword}{RGB}{40,90,160}
\definecolor{oplcomment}{RGB}{90,90,90}
\definecolor{oplnumber}{RGB}{110,110,110}

\lstdefinelanguage{OPL}{
  morekeywords={int,float,range,dvar,boolean,maximize,subject,to,sum},
  sensitive=true,
  morecomment=[l]{//},
  morecomment=[s]{/*}{*/},
  morestring=[b]"
}

\lstdefinelanguage{GAMS}{
  morekeywords={Set,Sets,Parameter,Parameters,Scalar,Binary,Variable,Variables,
    Equation,Equations,Model,Solve,using,maximizing,all},
  sensitive=false,
  morecomment=[l]{*},
  morestring=[b]"
}

\lstdefinelanguage{Mosel}{
  morekeywords={model,uses,declarations,end-declarations,array,of,real,
    forall,in,do,end-do,sum,is_integer,is_binary,end-model},
  sensitive=true,
  morecomment=[l]{!},
  morestring=[b]"
}

\lstdefinelanguage{AIMMS}{
  morekeywords={Model,Set,SubsetOf,Index,Definition,Parameter,IndexDomain,
    InitialData,data,ElementParameter,Range,Property,Stochastic,Stage,Variable,
    Binary,Constraint,MathematicalProgram,Objective,Direction,Type,MIP,
    Procedure,Body,if,then,else,endif,or,not,sum,minimize,raise,error,display},
  sensitive=false,
  morecomment=[l]{!},
  morecomment=[l]{\#\#},
  morestring=[b]",
  morestring=[b]'
}

\lstdefinelanguage{LINGO}{
  alsoletter={@},
  morekeywords={MODEL,SETS,ENDSETS,DATA,ENDDATA,MIN,END,
    @SUM,@FOR,@BIN,@SPSTGVAR,@SPSTGRNDV,@SPDISTTABLE},
  sensitive=false,
  morecomment=[s]{!}{;}
}

\lstdefinestyle{model}{
  basicstyle=\ttfamily\small,
  breaklines=true,
  columns=fullflexible,
  commentstyle=\color{oplcomment},
  frame=single,
  keepspaces=true,
  keywordstyle=\color{oplkeyword}\bfseries,
  numbers=none,
  numberstyle=\tiny\color{oplnumber},
  showstringspaces=false
}

\lstdefinestyle{opl}{
  style=model,
  language=OPL
}

\lstdefinestyle{gams}{
  style=model,
  language=GAMS
}

\lstdefinestyle{smps}{
  style=model,
  language={},
  columns=fixed
}

\lstdefinestyle{mosel}{
  style=model,
  language=Mosel
}

\lstdefinestyle{stochasticopl}{
  style=opl,
  morekeywords={stoch,var,minimize,expected,forall,in,maxint}
}

\lstdefinestyle{pyopl}{
  style=opl,
  morekeywords={random,stages,minimize,E,Pr}
}

\lstdefinestyle{aimms}{
  style=model,
  language=AIMMS
}

\title{A survey of AMLs in stochastic programming}
\author{Roberto Rossi\\University of Edinburgh Business School}

\begin{document}
\maketitle

\begin{abstract}
Algebraic modelling languages (AMLs) let analysts state mathematical programs in
notation close to the mathematics and pass them to many solvers. Stochastic
programs add random variables, decision stages, chance constraints and risk
measures. Classical AMLs have no constructs for these. This survey reviews
forty years of literature on stochastic AMLs. In particular, we review eighteen
approaches to modelling stochastic programs, from the SMPS exchange format
(1987) to recent Julia and Python libraries. We express one running example, a
stochastic lot-sizing problem, in twelve of them. We
then compare how each takes uncertainty as input, how it encodes nonanticipativity,
and how it solves the model. Three findings stand out. Most approaches
keep the decision-information staging structure outside the equations, making it difficult to trace it. 
Few accept a general joint law instead of scenario paths or independent per-stage distributions, and few embed
expectations, risk measures or chance constraints in expressions. Additionally, the 
underpinning solution method often shapes the modelling abstractions in the language.
Our analysis identifies six desirable features a stochastic AML should display.
No existing approach offers all of them.
In our conclusions, we reflect on how to overcome existing AMLs limitations, 
and we sketch a blueprint for an enhanced language, in which stages, constraints,
distributions and risk operators are stated at a high level of abstraction, whilst
the choice of the most appropriate solution route is left to the compiler in line 
with Freuder's Holy Grail of programming: the user states the problem, 
the computer solves it.
\end{abstract}

\section{Introduction}

Operational Research (OR) \cite{hillier2024-mp} applies advanced 
analytical methods, such as mathematical programming 
\cite{Gomory1965} and simulation \cite{tocher1963art}, to solve complex 
organisational problems in a variety of sectors, including supply chain 
management \cite{silver1998}, airport operations \cite{jacquillat2015}, 
and workforce planning \cite{jaillet2022}.

Mathematical programming is a key tool in OR used to formulate real-world 
problems as optimisation models —-- also called {\em mathematical programs} —-- 
that are built on decision variables, constraints, and objective 
function(s), and that can be solved by using off-the-shelf solvers 
such as Gurobi \cite{gurobi2024} and HiGHS \cite{huangfu2018-eq}.

A mathematical program in {\em canonical form} is defined as follows:
\[
\begin{alignedat}{2}
\min_{x}\quad & f(x) \\
\text{subject to}\quad & g_i(x) \leq 0 &\quad& \forall i \in \mathcal{I}, \\
                        & h_j(x) = 0    &\quad& \forall j \in \mathcal{J},
\end{alignedat}
\]
where $x \in \mathbb{R}^n$ is the vector of decision variables, $f(x)$ is
the objective function, and $g_i(x) \leq 0$ and $h_j(x) = 0$ are the
inequality and equality constraints, respectively. Different assumptions
on the nature of $x$, $f$, $g$ and $h$ lead to various specialisations, such
as linear programming, integer programming, quadratic programming, etc.

Consider the Wagner-Whitin's dynamic lot sizing problem \cite{wagner1958-ku},
a traditional problem in OR.
In this problem, a decision maker considers a single-item single-stocking location
inventory control problem in which they must plan replenishments over a
finite horizon comprising $T$ periods. There are fixed ($K$) and variable per-unit 
($v$) costs for placing an order. Demand $d_t$ in period $t$ is deterministic and 
varies over time. A holding cost $h$ is charged on each unit of closing stock, 
including at the end of period $T$. Shortages are not allowed. 
The problem can be expressed as a mathematical program as follows.
Let $q_t$ denote the quantity ordered or produced in period $t$, $I_t$ the
closing inventory, and $z_t$ a binary variable indicating whether an order
or production setup occurs. Let $I_0=0$ denote the initial inventory. With
$M_t=\sum_{k=t}^{T}d_k$, a mixed-integer linear formulation is
\begin{align}
\min_{q,I,z}\quad
  & \sum_{t=1}^{T}\left(Kz_t+vq_t+hI_t\right)
    \label{eq:ww-objective} \\
\text{subject to}\quad
  & I_{t-1}+q_t-d_t=I_t,
    && t=1,\ldots,T, \label{eq:ww-balance} \\
  & z_t\leq q_t\leq M_tz_t,
    && t=1,\ldots,T, \label{eq:ww-setup} \\
  & q_t,I_t\in\mathbb{Z}_{\geq 0},\quad z_t\in\{0,1\},
    && t=1,\ldots,T. \label{eq:ww-domains}
\end{align}
The objective captures setup, production and holding costs. Inventory balance
and nonnegative stock ensure that demand is met without shortages. The
linking constraints set $z_t=1$ when production is positive and
bound production by total remaining demand. For the sake of presentation, 
we assume that demand takes integer values.

The mathematical programming formulation presented formalises the problem
in algebraic notation. It is an {\em abstract} formulation, as several parameters ---
such as demand values, costs, etc --- are not yet instantiated; if they were, the formulation 
would be termed {\em concrete}.
It is compact and readable, but it cannot be directly inputted into a solver.
For a solver to accept it, it must be turned into a concrete instance and expressed
in a suitable modelling language or in a solver input format \cite{gurobi2024} such as MPS or LP.

{\bf Algebraic Modelling Languages} (AMLs) \cite{kallrath2004} let users express
mathematical programs in a declarative style that mirrors algebraic notation; 
examples of AMLs include AMPL \cite{fourer1990}, GAMS \cite{gams2021}, 
and OPL \cite{vanhentenryck1999}. 
AMLs separate model from data and compile to multiple solver back ends, 
aiding readability, auditability, and solver independence.

\begin{lstlisting}[style=opl,firstline=18,lastline=44,caption={OPL single-item lot-sizing model (excerpt; full source in Listing~\ref{lst:opl-lot-sizing-model-full})},label={lst:opl-lot-sizing-model}]
minimize 
  sum(t in Periods) (
    setupCost[t] * setup[t] +
    unitCost[t] * production[t] +
    holdingCost[t] * inventory[t] );

subject to {
  // Inventory balance in the first period.
  FirstPeriodBalance:
    inventory[1] == initialInventory + production[1] - demand[1];

  // Carry inventory forward while meeting each period's demand.
  forall(t in 2..T)
    InventoryBalance:
      inventory[t] == inventory[t-1] + production[t] - demand[t];

  // Production is possible only when a setup is made. The bound is the
  // total remaining demand, since producing more cannot be useful here.
  forall(t in Periods)
    SetupProductionUpperBound:
      production[t] <= sum(k in t..T) demand[k] * setup[t];

  // A setup indicator is on only when at least one unit is produced.
  forall(t in Periods)
    SetupProductionLowerBound:
      setup[t] <= production[t];
}
\end{lstlisting}

\begin{lstlisting}[style=opl,caption={Data for the OPL lot-sizing model},label={lst:opl-lot-sizing-data}]
T = 5;
initialInventory = 0;
demand = [20, 15, 25, 10, 20];
setupCost = [100, 90, 110, 80, 95];
unitCost = [4.0, 4.2, 3.8, 4.1, 3.9];
holdingCost = [0.5, 0.6, 0.4, 0.7, 0.5];
\end{lstlisting}

Listings~\ref{lst:opl-lot-sizing-model} and~\ref{lst:opl-lot-sizing-data}
formulate Wagner-Whitin's dynamic lot-sizing problem using OPL. Keeping model and data
separate allows the same formulation to be reused with different input values.
The same lot-sizing problem can be expressed in GAMS, as shown in
Listings~\ref{lst:gams-lot-sizing-model} and~\ref{lst:gams-lot-sizing-data}.
Both AMLs define the same decisions, costs, and inventory logic, but use
different constructs for indexing periods, linking setup to production, and
supplying data. This illustrates how AMLs can vary in their modelling
constructs and levels of abstraction \cite{giunchiglia1992-lg}; their relative
expressiveness depends on the problem and how the language is used.

\begin{lstlisting}[style=gams,firstline=19,lastline=35,caption={GAMS single-item lot-sizing model (excerpt; full source in Listing~\ref{lst:gams-lot-sizing-model-full})},label={lst:gams-lot-sizing-model}]
Objective..
    totalCost =e= sum(t,
        setupCost(t) * setup(t)
      + unitCost(t) * production(t)
      + holdingCost(t) * inventory(t));

FirstPeriodBalance..
    inventory('1') =e= initialInventory + production('1') - demand('1');

InventoryBalance(t)$(ord(t) > 1)..
    inventory(t) =e= inventory(t-1) + production(t) - demand(t);

SetupProductionUpperBound(t)..
    production(t) =l= remainingDemand(t) * setup(t);

SetupProductionLowerBound(t)..
    setup(t) =l= production(t);
\end{lstlisting}

\begin{lstlisting}[style=gams,caption={Data for the GAMS lot-sizing model},label={lst:gams-lot-sizing-data}]
Sets
    t "planning periods" /1*5/;

Parameters
    demand(t)      /1 20, 2 15, 3 25, 4 10, 5 20/
    setupCost(t)   /1 100, 2 90, 3 110, 4 80, 5 95/
    unitCost(t)    /1 4.0, 2 4.2, 3 3.8, 4 4.1, 5 3.9/
    holdingCost(t) /1 0.5, 2 0.6, 3 0.4, 4 0.7, 5 0.5/;

Scalar initialInventory /0/;
\end{lstlisting}

Finally, the same lot-sizing problem instance can be expressed by using a low-level 
{\em solver input language} such as Mathematical Programming System (MPS), as shown in Listing~\ref{lst:mps-lot-sizing-model}.
Solver input languages are convenient data interchange facilities, but they are 
generally not human-friendly and they do not separate abstract models from instance data.

\begin{lstlisting}[style=smps,firstline=19,lastline=26,caption={MPS single-item lot-sizing model (excerpt; full source in Listing~\ref{lst:mps-lot-sizing-model-full})},label={lst:mps-lot-sizing-model}]
COLUMNS
    MARK0000  'MARKER'                 'INTORG'
    production_1  Obj       4
    production_1  ub_0      1
    production_1  ub_5      -1
    production_1  eq_0      -1
    production_2  Obj       4.2000000000000002
    production_2  ub_1      1
\end{lstlisting}

\subsection{Stochastic AMLs}

Many problems tackled in the OR literature by using mathematical programming
are deterministic. This means the decision maker assumes all problem parameters
are known before the problem is solved. Deterministic mathematical programming 
problems generally have a compact mathematical formulation expressed via algebraic 
equations. Modellers can therefore take advantage of facilities offered by AMLs and 
express a model by using conventional mathematical notation, as shown in the previous section. 
A compiler then translates these high-level models to a form understandable by mathematical 
programming solvers. In reality, however, uncertainty is often present and decisions must be 
taken before demand, costs or resource availability are known. 

When one or more problem parameters are uncertain, decisions must take this uncertainty 
into account; additionally, we often encounter a staged decision process in which later 
decisions must taken into account what has been observed. The branch of mathematical programming 
that models problems of decision making under uncertainty is {\bf Stochastic Programming} (SP) \cite{birge2011}. 
In SP, once more, the decision maker expresses problems as optimisation models --- also
called {\em stochastic programs}. In addition to problem parameters, decision variables, 
constraints and an objective function, stochastic programs feature abstractions that
are useful to model uncertainty: random variables, stochastic constraints, decision stages, 
chance constraints, and measures such as expectation, variance, conditional value at risk, 
which may appear in the constraints or in the objective function. An AML for SP must 
therefore not only express decision variables, constraints and objectives, but also 
capture these additional abstractions.

SP typically represents uncertain quantities through probability distributions.
Nevertheless, there are other possible ways to capture uncertainty. 
For instance, Robust Optimisation \cite{soyster1973-ul,bental2009robust} employs
uncertainty sets, while Distributionally Robust Optimisation \cite{scarf1958minmax,delage2010distributionally}
optimises against the worst-case probability distribution within a given ambiguity set.
To keep our discussion focused, in this work we will remain focussed on traditional SP.

As it is the case for deterministic mathematical programs, there are many different kinds of
SPs, e.g. recourse programs, chance-constrained programs, programs featuring
dependence of random outcomes on past decisions etc. Twenty years ago, \cite{1105.90337} 
discussed the fact that most of the difficulties to model uncertainty through SP originate from 
the lack of an agreed standard of representation. More specifically, the authors note the 
absence of a widely accepted syntax for describing stochastic programs. 
This also affects SP formulations found in the literature, which are often restricted to 
specific classes of SPs. 

We believe that part of this confusion originates from {\em authors operating at various levels
of abstraction} and not correctly identifying what belongs to the model and what to the implementation
of a bespoke solution method. In turn, this is likely due to the fact that most research on SP 
centres on developing efficient solution methods rather than expressive modelling languages.
For instance, in the taxonomy presented in \cite{gassmann2007smps}, recourse
SPs are split into two categories: problems with explicit scenario tree and problems with
implicit scenario tree. In an SP, the stochastic decision process can be described as an alternation
of decisions and random realisations. If the process is discrete, it can be represented as a scenario 
tree that represents how uncertainty unfolds over decision stages. A path in the tree represents a scenario, 
which has a given probability. Deciding if information about randomness should be encoded 
as a scenario tree or in a different form is clearly an implementation matter, it is not necessarily
part of the problem formulation. Likewise, the decision of representing an SP by using, say, a 
nested dual block angular structure is again an implementation matter, and one may of course 
decide to adopt an alternative representation that does not involve matrixes or a scenario trees.

On this account, the goal of this study is to review several systems for modelling stochastic 
programs, from the SMPS exchange format (1987) to recent Julia and Python libraries. 
Our aim is to critically analyse how stochastic AMLs abstractions have evolved over time.
For this reason, we focus predominantly on systems that use an algebraic notation for expressing the models.
Our analysis is comparative: we will present the same model written in different AMLs and 
appraise advantages and drawbacks of modelling constructs and strategies enabled by various 
stochastic AMLs that have been proposed over the years. In turn, this aims at deepening our 
understanding of what features are desirable in an ``ideal'' stochastic AML, and thus at 
creating a blueprint for it. Before proceeding with our survey, we next discuss the structure 
of a stochastic program and traditional deterministic-equivalent reformulation strategies.

\subsubsection{The structure of a stochastic program}\label{sec:structure_of_an_sp}

In a deterministic mathematical program, we find one decision vector $x$ 
chosen at once; this is not the case in a multi-stage stochastic program, in
which decisions and observations of random quantities are interleaved across multiple stages.
To capture this dynamic, we must introduce stages $t\in\{1,\ldots,T\}$ and partition 
the decision vector $x$ and the random vector $\xi$ across these stages. The resulting
{\bf decision stage structure} is:
\[
\mathcal{S}\triangleq[
\langle x_1,\xi_1 \rangle,\langle x_2,\xi_2 \rangle,\ldots,\langle x_T,\xi_T \rangle
]
\] 
where $x_t$ captures decisions taken at stage $t$, $\xi = (\xi_1, \dots, \xi_T)$
is a stochastic process on a probability space $(\Omega, \mathcal{F}, \mathbb{P})$, 
and $\xi_t$ captures uncertainty realised by stage $t$, after $x_t$ is taken.
$\mathcal{S}$ must be read, from left to right, as follows: at stage $t$, choose $x_t$
using only observations $\xi_1$,\ldots,$\xi_{t-1}$, then observe $\xi_t$. 
This construct implicitly captures the history (filtration) 
$\mathcal{F}_t \triangleq \sigma(\xi_1,\dots,\xi_{t-1}) \subseteq \mathcal{F}$ available at stage $t$. 
Once decision and random variables are partitioned
across stages as shown above, each decision becomes $\mathcal{F}_t$-measurable,
meaning $x_t$ can depend on past realisations up to stage $t-1$, but 
not on future ones not yet observed. 

A finite-horizon multistage SP can therefore be written in the following {\em canonical form}:
\[
\begin{aligned}
\min_{x_1, \dots, x_T} \quad & \mathcal{R}\bigl[f(x_1, \dots, x_T, \xi)\bigr] \\
\text{s.t.} \quad & g_i(x_1, \dots, x_T, \xi) \le 0 \quad \text{a.s.}, \quad i \in I \\
                   & h_j(x_1, \dots, x_T, \xi) = 0 \quad \text{a.s.}, \quad j \in J \\
                   & \mathbb{P}\bigl(c_k(x_1, \dots, x_T, \xi) \le 0\bigr) \ge p_k, \quad k \in K \\
                   & \mathcal{R}_\ell\bigl[r_\ell(x_1, \dots, x_T, \xi)\bigr] \le b_\ell, \quad \ell \in L \\
                   & x_t \in \mathcal{X}_t(\xi), \quad x_t \triangleleft \mathcal{F}_t, \quad t = 1, \dots, T
\end{aligned}
\]
where $x_t \triangleleft \mathcal{F}_t$ denotes $\mathcal{F}_t$-measurability (nonanticipativity), and
$\mathcal{R}$ is a risk/aggregation functional, e.g., expectation or conditional value at risk.
The chance constraints require satisfaction probabilities of at least $p_k \in (0,1]$.
The risk constraints embed again a risk/aggregation functional $\mathcal{R}_\ell$ bounded by $b_\ell$.
Any constraint index set $I$, $J$, $K$ or $L$ may be empty.
Observe that domain restrictions $x_t \in \mathcal{X}_t(\xi)$ and constraints may now depend on $\xi$.
It is important to note that, in the formulation above, one may replace $x_t \triangleleft \mathcal{F}_t$ with $\mathcal{S}$ 
to express nonanticipativity.
Finally, we make no linearity or convexity assumptions. The model can also, in principle, 
be extended to capture the more challenging continuous and infinite horizon case, and 
decisions that change future outcome distributions.


\subsubsection{Deterministic-equivalent reformulations}

An SP in canonical form can often be reformulated into a deterministic-equivalent model, which 
can then be expressed using traditional AMLs. In fact, there may be multiple ways to do this, 
and each possible reformulation may be more or less efficient.

\begin{figure}[tbp]
\centering
\begin{minipage}[t]{0.48\linewidth}
\centering
\textbf{(a) One vector per node}\par\medskip
\begin{tikzpicture}[x=1.65cm,y=0.95cm,every node/.style={font=\small},
  decision/.style={draw,circle,inner sep=2pt,minimum size=8mm}]
\node at (0,2.25) {$t=1$};
\node at (1,2.25) {$t=2$};
\node at (2,2.25) {$t=3$};
\node[decision] (n1) at (0,0) {$x^1$};
\node[decision] (n2) at (1,1) {$x^2$};
\node[decision] (n3) at (1,-1) {$x^3$};
\node[decision] (n4) at (2,1.5) {$x^4$};
\node[decision] (n5) at (2,0.5) {$x^5$};
\node[decision] (n6) at (2,-0.5) {$x^6$};
\node[decision] (n7) at (2,-1.5) {$x^7$};
\draw[->] (n1) -- (n2);
\draw[->] (n1) -- (n3);
\draw[->] (n2) -- (n4);
\draw[->] (n2) -- (n5);
\draw[->] (n3) -- (n6);
\draw[->] (n3) -- (n7);
\foreach \i/\y in {1/1.5,2/0.5,3/-0.5,4/-1.5}
  \node[anchor=west] at (2.3,\y) {$s=\i$};
\node at (1,-2.25) {7 decision vectors};
\end{tikzpicture}
\end{minipage}\hfill
\begin{minipage}[t]{0.50\linewidth}
\centering
\textbf{(b) One vector per stage and scenario}\par\medskip
\begin{tikzpicture}[x=1.65cm,y=0.95cm,every node/.style={font=\small},
  decision/.style={draw,rectangle,inner sep=3pt}]
\node at (0,2.25) {$t=1$};
\node at (1,2.25) {$t=2$};
\node at (2,2.25) {$t=3$};
\foreach \s/\y in {1/1.5,2/0.5,3/-0.5,4/-1.5} {
  \foreach \t in {1,2,3}
    \node[decision] (s\s t\t) at (\t-1,\y) {$y_{\t}^{\s}$};
  \draw[->] (s\s t1) -- (s\s t2);
  \draw[->] (s\s t2) -- (s\s t3);
  \node[anchor=west] at (2.3,\y) {$s=\s$};
}
\draw[densely dashed,thick] (s1t1) -- (s2t1) -- (s3t1) -- (s4t1);
\draw[densely dashed,thick] (s1t2) -- (s2t2);
\draw[densely dashed,thick] (s3t2) -- (s4t2);
\node at (1,-2.25) {12 decision vectors};
\end{tikzpicture}
\end{minipage}
\caption{Two representations of the same three-stage information structure.
Original diagrams based on the example in \cite{1105.90337}.
Arrows connect successive stages; dashed links in (b) impose equality between
decision vectors whose scenarios have the same observed history.}
\label{fig:fg-formulations}
\end{figure}
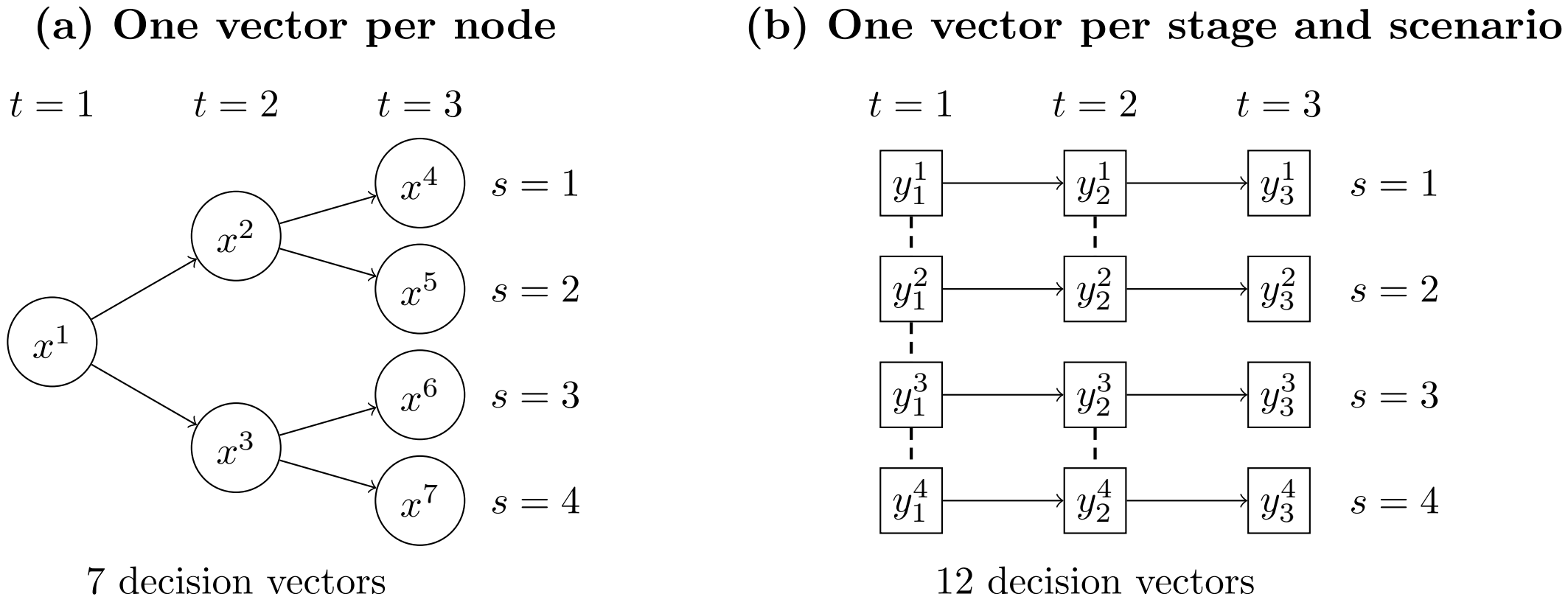

We consider two deterministic-equivalent formulations of multistage stochastic programs: 
a node-indexed event-tree formulation and a scenario-indexed formulation with explicit nonanticipativity
constraints. These formulations are often used by stochastic AML systems as targets for compilation to
a deterministic AML model.
We use a problem with three stages and four scenarios (Figure~\ref{fig:fg-formulations}) to illustrate concepts. 

In the {\bf node-indexed formulation}, 
one decision vector is assigned to each node.
All four scenarios therefore {\em share} the first-stage vector $x^1$.
At the second stage, scenarios 1 and 2 share $x^2$, while scenarios 3 and 4
share $x^3$. Finally, each scenario has its own third-stage vector. 
Nonanticipativity is enforced implicitly: scenarios with the same observed 
history use the same decision variable.

In the {\bf scenario-indexed formulation}, let $y_t^s$ denote the decision vector at
stage $t$ in scenario $s$. Each scenario has its own {\em copy} of all three stage
vectors. The following nonanticipativity, or locking, constraints recover the
shared decisions in the tree:
\begin{equation}
y_1^1 = y_1^2 = y_1^3 = y_1^4,\quad y_2^1 = y_2^2,\quad y_2^3 = y_2^4.
\label{eq:fg-locking}
\end{equation}
The node-indexed model uses seven decision vectors, whereas the
scenario-indexed model uses twelve, linked by five vector equalities.
Without these equalities, earlier decisions could depend on future outcomes.

We shall next illustrate these concepts in an inventory setting. Consider the
deterministic single-item dynamic lot-sizing problem from the previous
section. The planning horizon, initial inventory, setup costs, unit production
costs and holding costs are unchanged, demand is uncertain. We use four
equally likely scenarios, each specifying demand over the same five periods.
All scenarios share demand in period 1; in period 2, demand is either 15 or 10;
in period 3, it is either 25 or 20. In period 4 and period 5, demands are 10 and
20 in every scenario.

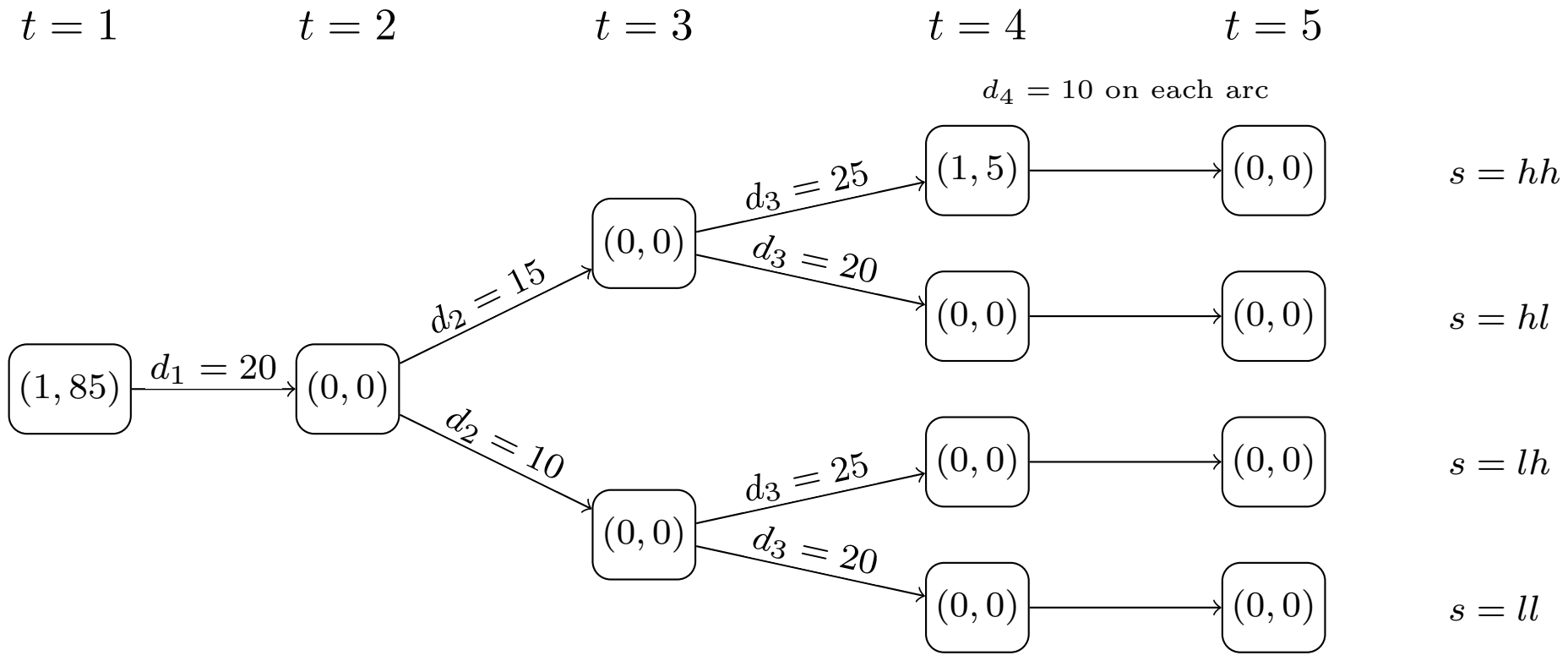
\begin{figure}[tbp]
\centering
\begin{tikzpicture}[x=1.45cm,y=0.95cm,every node/.style={font=\scriptsize},
  decision/.style={draw,rounded corners,inner sep=2pt,minimum height=7mm},
  observation/.style={midway,above,sloped,fill=white,inner sep=1pt}]
\foreach \t/\x in {1/0,2/1.5,3/3.1,4/4.9,5/6.5}
  \node[font=\small] at (\x,3) {$t=\t$};
\node[decision] (d1) at (0,0) {$(1,85)$};
\node[decision] (d2) at (1.5,0) {$(0,0)$};
\node[decision] (d3h) at (3.1,1.2) {$(0,0)$};
\node[decision] (d3l) at (3.1,-1.2) {$(0,0)$};
\node[decision] (d4hh) at (4.9,1.8) {$(1,5)$};
\node[decision] (d4hl) at (4.9,0.6) {$(0,0)$};
\node[decision] (d4lh) at (4.9,-0.6) {$(0,0)$};
\node[decision] (d4ll) at (4.9,-1.8) {$(0,0)$};
\node[decision] (d5hh) at (6.5,1.8) {$(0,0)$};
\node[decision] (d5hl) at (6.5,0.6) {$(0,0)$};
\node[decision] (d5lh) at (6.5,-0.6) {$(0,0)$};
\node[decision] (d5ll) at (6.5,-1.8) {$(0,0)$};
\draw[->] (d1) -- node[observation] {$d_1=20$} (d2);
\draw[->] (d2) -- node[observation] {$d_2=15$} (d3h);
\draw[->] (d2) -- node[observation] {$d_2=10$} (d3l);
\draw[->] (d3h) -- node[observation] {$d_3=25$} (d4hh);
\draw[->] (d3h) -- node[observation] {$d_3=20$} (d4hl);
\draw[->] (d3l) -- node[observation] {$d_3=25$} (d4lh);
\draw[->] (d3l) -- node[observation] {$d_3=20$} (d4ll);
\foreach \s in {hh,hl,lh,ll} {
  \draw[->] (d4\s) -- (d5\s);
}
\node[font=\tiny] at (5.7,2.45) {$d_4=10$ on each arc};
\foreach \s/\y in {hh/1.8,hl/0.6,lh/-0.6,ll/-1.8}
  \node[anchor=west] at (7.35,\y) {$s=\s$};
\end{tikzpicture}
\caption{Optimal production policy for the stochastic lot-sizing instance. 
Nodes show $(z_t,q_t)$; arcs reveal demand after the preceding period's decisions. 
Expected cost is $556.625$.}
\label{fig:fg-lot-sizing}
\end{figure}

In each period, setup and production are chosen before current demand is
observed; closing inventory is then determined by inventory balance constraints.
Consequently, $q_t$ and $z_t$ may depend on demands through period $t-1$,
whereas $I_t$ also reflects period-$t$ demand. Production and setup must
therefore agree across all scenarios in periods 1 and 2. In period 3 they
may depend on period-2 demand, and from period 4 they may depend on both
uncertain demands. Figure~\ref{fig:fg-lot-sizing} shows the resulting production policy.

We now express this scenario-indexed lot-sizing formulation in OPL.
Listing~\ref{lst:opl-stochastic-lot-sizing-model} shows the nonanticipativity
constraints. Appendix listings~\ref{lst:opl-stochastic-lot-sizing-model-full}
and~\ref{lst:opl-stochastic-lot-sizing-data} give the full model and its data.
Note that scenario-indexed copies of decision variables are linked 
according to the information available when each quantity is determined.
The tuple type \texttt{HistoryLink} records a period and a pair of scenarios
whose pre-period demand histories agree. A single set \texttt{Linked}
then links $z_t$ and $q_t$. 

\begin{lstlisting}[style=opl,firstline=51,lastline=57,caption={Nonanticipativity constraints in OPL (excerpt; full source in Listing~\ref{lst:opl-stochastic-lot-sizing-model-full})},label={lst:opl-stochastic-lot-sizing-model}]
  forall(link in Linked) {
    LockSetup:
      setup[link.period][link.scenario1] == setup[link.period][link.scenario2];

    LockProduction:
      production[link.period][link.scenario1] == production[link.period][link.scenario2];
  }
\end{lstlisting}

\section{AMLs for stochastic programming}

As the previous section demonstrates, the absence of abstractions related to uncertainty modelling makes it challenging to employ 
classical AMLs. These languages do not feature suitable modelling constructs for SP, since they were not designed to 
capture uncertainty or to model this class of problems. In special cases, the stochastic problem can be reduced to 
a simple deterministic equivalent model which can be easily handled by existing mixed integer linear programming solvers. 
However, to reuse existing AML and solvers the decision maker usually has to adopt extensive scenario-based
representations which increase exponentially the number of constraints and variables in the model. 
The fact is that one has to effectively adopt ``tricks'' that enable existing tools --- i.e. mathematical programming solvers 
and languages --- to fit a purpose they were not designed to accomplish. 

\begin{figure}[H]
\centering
\begin{tikzpicture}[x=0.27cm,y=0.45cm,every node/.style={font=\small},
  span/.style={line width=2pt,line cap=round}]
\foreach \year in {1987,1990,1995,2000,2005,2010,2015,2020,2026} {
  \draw[gray!25] (\year-1987,0) -- (\year-1987,14.45);
  \draw[gray] (\year-1987,0) -- (\year-1987,-0.14)
    node[below,font=\footnotesize] {\year};
}
\draw[gray] (0,0) -- (2026-1987,0);
\node[below,font=\footnotesize] at (19.5,-0.72) {Year};
\foreach \row/\name/\first/\last/\ink in {
  14/{\href{https://github.com/scipopt/scip/blob/5e1c635532064f19ced80031427b1c048f748e6a/src/scip/reader_smps.c}{SMPS}}/1987/2026/blue!70!black,
  13/StAMPL/2003/2009/teal!85!black,
  12/Xpress-SP/2005/2005/red!75!black,
  11/SAMPL/2005/2011/orange!85!black,
  10/Stochastic OPL/2006/2006/violet!80!black,
  9/{\href{https://documentation.aimms.com/release-notes.html\#aimms-26-3-2-release-august-07-2026-build-26-3-2-1}{AIMMS}}/2006/2026/olive!85!black,
  8/{\href{https://doi.org/10.1007/s12532-009-0008-2}{SML}}/2009/2009/blue!55!black,
  7/{\href{https://www.lindo.com/products/lingo22newfeat.php}{LINGO}}/2010/2026/teal!65!black,
  6/{\href{https://github.com/Pyomo/pysp/commits}{PySP}}/2010/2021/magenta!65!black,
  5/{\href{https://www.gams.com/54/docs/UG_EMP_SP.html}{GAMS EMP}}/2012/2026/yellow!60!black,
  4/{\href{https://github.com/odow/SDDP.jl/commits}{SDDP.jl}}/2017/2026/green!50!black,
  3/{\href{https://github.com/martinbiel/StochasticPrograms.jl/commits}{StochasticPrograms.jl}}/2018/2022/brown!85!black,
  2/{\href{https://github.com/Pyomo/mpi-sppy/commits}{mpi-sppy}}/2020/2026/cyan!65!black,
  1/{\href{https://pypi.org/project/rsome/1.3.1/}{RSOME}}/2020/2024/purple!85!black} {
  \node[anchor=east] at (-0.55,\row) {\name};
  \ifnum\first=\last\relax
    \fill[\ink] (\first-1987,\row) circle[radius=1.4pt];
  \else
    \draw[span,\ink] (\first-1987,\row) -- (\last-1987,\row);
  \fi
}
\draw[teal!65!black,fill=white] (2009-1987,7) circle[radius=1.4pt];
\end{tikzpicture}
\caption{Documented activity for stochastic AMLs surveyed.}
\label{fig:stochastic-aml-timeline}
\end{figure}
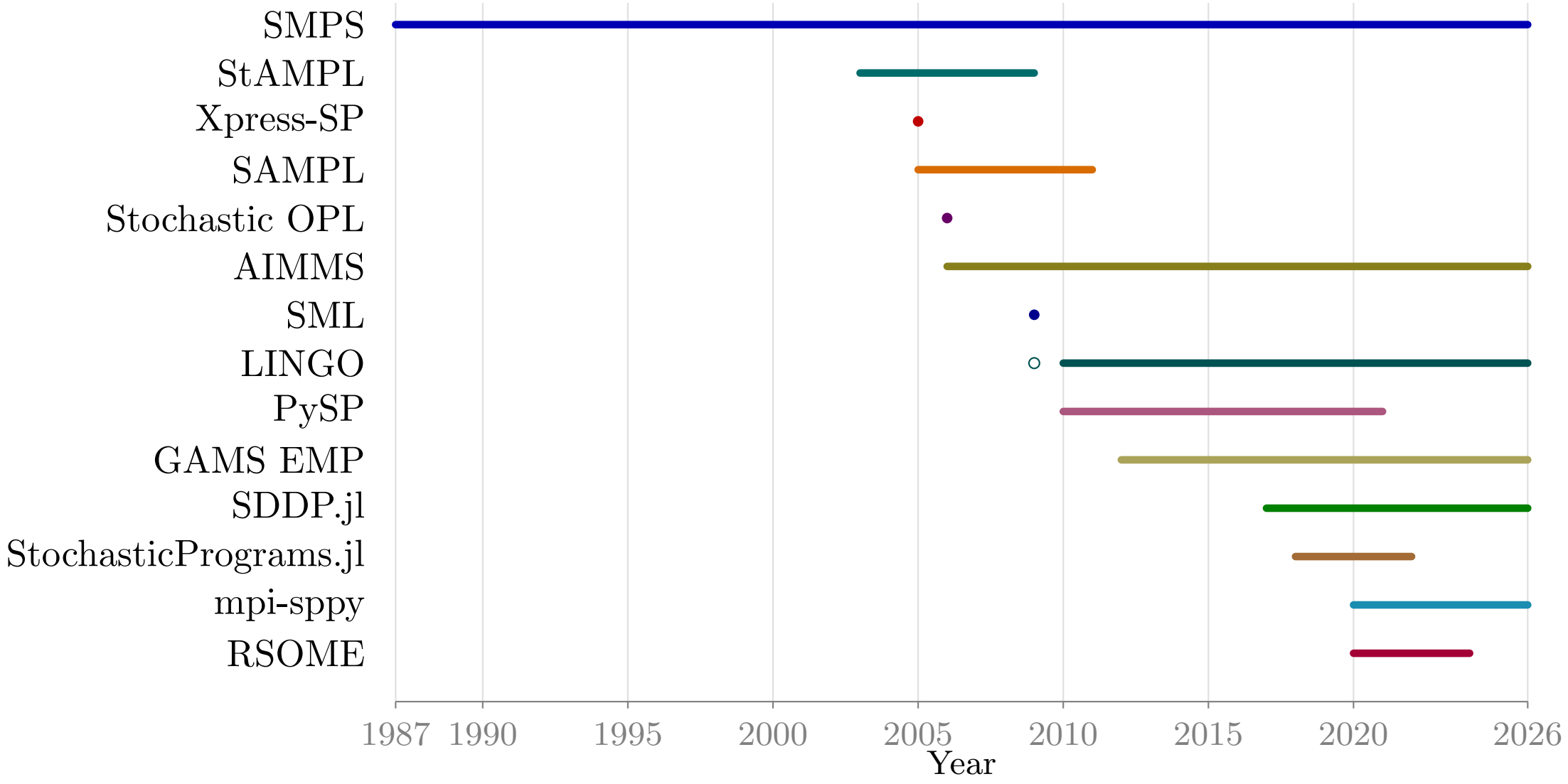

In what follows, we compare AMLs that feature dedicated stochastic modelling constructs, 
as well as tools that add stochastic solution support to a deterministic model. 
Many of the tools we survey are no longer in use (e.g. SAMPL). Some of them have been completely
withdrawn from the market by their owner and cannot be found or used anymore (e.g. X-PRESS SP). 
Other are academic projects no longer maintained nor available (e.g. Stochastic OPL, SML).
In other cases, the code has survived and can be utilised, albeit mostly for academic/archival purposes (e.g. SMPS).
A few others are actively used by the research community and are being actively developed (Figure~\ref{fig:stochastic-aml-timeline}).
The rationale for surveying systems that are no longer in use is to investigate the nature of their abstractions and modelling constructs.
In particular, we examine what the modeller can express directly in the model and what must be supplied instead
separately to the solution procedure.

\subsection[SMPS (1987)]{SMPS \cite{coal1987} (1987)}

Birge et al. \cite{coal1987} introduced Stochastic MPS (SMPS), a standard input format for multiperiod stochastic linear programs.\footnote{We have made available a Python wrapper built upon the original FORTRAN implementation of SMPSReader by Gassmann at \url{https://github.com/gwr3n/smps}.} 
SMPS adopts a three-file structure comprising ``core,'' ``time,'' and ``stochastic'' files, which are used to represent stochastic linear and integer programs \cite{gassmann2005smps}.
Gassmann and Ireland \cite{gassmann1996} later discussed the SMPS extension alongside AML formulations. 
Fragnière et al. \cite{fragniere2000structure} described a structure-exploiting tool for algebraic modelling languages, 
and Gassmann and Schweitzer \cite{gassmann2001} proposed further extensions to SMPS. 
In 2002, Condevaux-Lanloy et al. \cite{condevaux2002} presented SISP, an interface between AMLs and stochastic programming solvers 
that can generate SMPS output. 
Gassmann and Kristjansson \cite{gassmann2007smps} subsequently explained later extensions through examples pairing mathematical formulations and small instances with corresponding SMPS files. 

We illustrate the three-file representation adopted by SMPS by using
our running stochastic lot-sizing example. The core file in Listing~\ref{lst:smps-lot-sizing-core}
stores a nominal model in MPS format; the time file in
Listing~\ref{lst:smps-lot-sizing-time} assigns its columns and rows to
decision stages; and the stochastic file in
Listing~\ref{lst:smps-lot-sizing-stochastic} describes how scenarios branch
and modify the nominal data. Together, these files encode the same
five-period, four-scenario integer problem as the OPL formulation above,
using six information stages to separate production from closing stock.

In the core file, \texttt{Xt}, \texttt{It} and \texttt{Yt} denote production
$q_t$, closing inventory $I_t$ and setup $z_t$, respectively. The
\texttt{BALt} rows impose inventory balance, with zero initial inventory;
\texttt{CAPt} imposes $q_t\leq M_t z_t$; and \texttt{MINt} imposes
$z_t\leq q_t$. The \texttt{INTORG}/\texttt{INTEND} markers declare integer
variables, while the \texttt{BV} bounds make setup decisions binary.
Production and inventory have the default nonnegative lower bounds.
The \texttt{COST} row contains unweighted setup, production and holding
costs: scenario probabilities do not feature in these coefficients, they only play a role 
when the stochastic model is assembled by combining the three files.

\begin{lstlisting}[style=smps,firstline=19,lastline=29,caption={SMPS columns for the first two periods (excerpt; full source in Listing~\ref{lst:smps-lot-sizing-core-full})},label={lst:smps-lot-sizing-core}]
COLUMNS
    MARK0000  'MARKER'  'INTORG'
    X1        COST      4         BAL1      1
    X1        CAP1      1         MIN1     -1
    Y1        COST      100       CAP1     -90
    Y1        MIN1      1
    I1        COST      0.5       BAL1     -1
    I1        BAL2      1
    X2        COST      4.2       BAL2      1
    X2        CAP2      1         MIN2     -1
    Y2        COST      90        CAP2     -70
\end{lstlisting}

The time file uses \texttt{PERIODS IMPLICIT}: each record identifies the
first column and row of an information stage. Stage \texttt{P1} contains
\texttt{X1}, \texttt{Y1} and their setup links. Stage \texttt{P2} begins
with \texttt{I1 BAL1}: it contains period-1 closing inventory and balance,
followed by period-2 production, setup and their links. Subsequent stages
follow the same pattern. The final stage, \texttt{P6}, contains only
\texttt{I5} and \texttt{BAL5}. Thus $q_t$ and $z_t$ belong to stage $t$,
while $I_t$ and the demand-$d_t$ balance row belong to stage $t+1$.

\begin{lstlisting}[style=smps,caption={SMPS time file assigning five operating periods to six information stages},label={lst:smps-lot-sizing-time}]
TIME          LOTSIZE
PERIODS       IMPLICIT
    X1        CAP1      P1
    I1        BAL1      P2
    I2        BAL2      P3
    I3        BAL3      P4
    I4        BAL4      P5
    I5        BAL5      P6
ENDATA
\end{lstlisting}

Each \texttt{SC} record in the stochastic file names a scenario, its
parent, its unconditional probability and its first differing stage.
The core demand path for \texttt{hh} is $(20,15,25,10,20)$.
Scenario \texttt{hl} branches from it at \texttt{P4}, setting period-3
demand to 20; \texttt{lh} branches from \texttt{hh} at \texttt{P3},
setting period-2 demand to 10; and \texttt{ll} branches from
\texttt{lh} at \texttt{P4}, also replacing period-3 demand by 20.
Unchanged data are inherited. Each complete scenario has probability
$0.25$.
Branching occurs before the variables at the named information stage.
Period-2 demand therefore changes $I_2$ and period-3 production, not
period-2 production. Shared history gives shared variables without
listing the OPL nonanticipativity equalities. The setup coefficients
remain fixed at the maximum-demand bounds $(90,70,55,30,20)$; only
balance constraints right-hand sides change between scenarios.

\begin{lstlisting}[style=smps,caption={SMPS stochastic file for the lot-sizing example},label={lst:smps-lot-sizing-stochastic}]
STOCH         LOTSIZE
SCENARIOS     DISCRETE
 SC hh        'ROOT'    0.25      P1
 SC hl        hh        0.25      P4
    RHS       BAL3      20
 SC lh        hh        0.25      P3
    RHS       BAL2      10
 SC ll        lh        0.25      P4
    RHS       BAL3      20
ENDATA
\end{lstlisting}

SMPS was a pioneering input format for SP and became a widely adopted
standard for exchanging numerical instances (see e.g.\ \cite{citeulike:541758}).
It accommodates a range of stochastic linear and integer programs. Our
lot-sizing example uses an explicit scenario tree, but the original format
also supports distributions for independent entries, including continuous
distributions, and blocks of dependent entries \cite[Section~2.3]{coal1987}.

Unlike the algebraic OPL listings, the SMPS files describe a numerical
instance through named matrix rows, columns and coefficient replacements.
The time file assigns rows and columns to stages, and the stochastic file
overlays uncertainty on the nominal model. This exposes the relevant
information structure to the solver, and the same overlay approach also appears
in later stochastic AMLs, such as SAMPL and PySP. For the modeller, however,
translating matrix entries back to inventory equations and indexed decisions 
is clearly challenging. This may be acceptable if we look at SMPS as a 
data interchange facility, but if we look at it as an AML, model readability is poor.
Additionally, SMPS does not express an abstract model independently 
of its instances.

Gassmann and Schweitzer addressed several limitations of the original
SMPS format, including its lack of support for chance-constrained programs,
while retaining separation of information across three files \cite[Section~4.3]{gassmann2001}. For an
individual chance constraint, the core file defines the row, while the
stochastic file names that row and gives its required satisfaction
probability. The reader must therefore once more consult both files to interpret the
constraint, a task that becomes harder as the model grows. 

StochOptFormat~\cite{dowsonGarciaStochOptFormat} is a more recent 
exchange format for multistage stochastic programs. It uses JSON to describe 
the problem as a policy graph, with a local optimisation subproblem at each node. 
We treat it as an exchange format and therefore exclude it from the AML comparison.
The JSON lists variables, constraints and coefficients explicitly, whereas
an AML can express the inventory balance once as an indexed equation.
The JSON file for our small running lot-sizing example spans almost 500 lines.

\subsection[Xpress-SP (2005)]{Xpress-SP \cite{dormer05} (2005)}

Dormer et al. describe Xpress-SP \cite{dormer05} as an extension of the
Xpress-Mosel modelling language \cite{colombani2004mosel},
developed by Dash Optimization (acquired by FICO in 2008) and
implemented through the \texttt{mmsp} module. Its types include random quantities
(\texttt{sprand}), expressions involving them (\texttt{sprandexp}),
adaptive decisions (\texttt{spvar}), stochastic linear constraints
and objectives (\texttt{splinctr}). The modeller assigns random quantities
and decisions to stages; Xpress-SP generates an extensive formulation
and passes it to Xpress Optimizer.

\begin{lstlisting}[style=mosel,firstline=24,lastline=49,caption={Stages and scenario generation in Xpress-SP (excerpt; full source in Listing~\ref{lst:xpress-sp-lot-sizing-full})},label={lst:xpress-sp-lot-sizing}]
 spsetstages(Stages)
 forall(t in Periods) do
  spsetstage(production(t), t)
  spsetstage(inventory(t), t+1)
  spsetstage(setup(t), t)
  production(t) is_integer
  inventory(t) is_integer
  setup(t) is_binary
 end-do
 forall(t in 2..3) spsetstage(randomDemand(t), t+1)

 probabilities := [0.5, 0.5]
 values := [15, 10]
 spsetdist(randomDemand(2), values, probabilities)
 values := [25, 20]
 spsetdist(randomDemand(3), values, probabilities)

 demand(1) := 20
 forall(t in 2..3) demand(t) := randomDemand(t)
 demand(4) := 10
 demand(5) := 20

 ! Maximum remaining demand permits stock carried past low-demand outcomes.
 capacity := [90, 70, 55, 30, 20]

 spgenexhtree
\end{lstlisting}

Listing~\ref{lst:xpress-sp-lot-sizing} adapts these constructs to the
running lot-sizing instance. Demand in
period 2 takes values 15 and 10 with equal probability; independently,
period-3 demand takes values 25 and 20 with equal probability. The other
demands are deterministic. The calls to \texttt{spsetdist} specify these
distributions, and \texttt{spgenexhtree} generates their four equiprobable
paths. In Xpress-SP, a random quantity is available to decisions at its
assigned stage. The listing therefore assigns production and setup in
period $t$ to stage $t$, but demand and closing inventory to stage $t+1$.
There are six information stages for five operating periods. This keeps
production nonanticipative while allowing inventory to reflect current
demand. Paths remain distinct after both uncertain demands have been
observed, even though subsequent demands are identical.
The deterministic \texttt{capacity} array supplies the same maximum-demand
setup bounds as the OPL and SMPS models. Production and inventory are
nonnegative by default and are declared integer; setups are binary.

Unlike the scenario-based OPL formulation, this model needs neither
scenario-indexed decision arrays nor explicit nonanticipativity
equalities. Setting \texttt{xsp\_scen\_based} to \texttt{false} selects
a node-based formulation. Instead of indexing scenarios 
explicitly in the model, instruction \texttt{spgenexhtree} automatically generates 
the scenario tree before optimisation. The stochastic objective is minimised in
expectation, so probability weights need not appear in \texttt{TotalCost}.
It should be noted that this is an adaptation of the published interface.
We could not compile the model as the legacy \texttt{mmsp} module 
has been withdrawn from the market and there is no publicly available
version. 

In addition to the features illustrated in our example, 
Xpress-SP also lets the modeller mark a stochastic linear constraint as
\texttt{global}. A regular constraint applies separately along each
relevant path in the scenario tree; a global constraint instead combines
values across scenarios or across nodes at a stage, weighted by their
probabilities. Xpress-SP supplies these weights automatically. Dormer et
al. use this construct to bound the probability of a shortage and to
formulate a bound on conditional value at risk
\cite[Section~6.7]{dormer05}. The \texttt{global} modifier supplies
probability weights for the whole constraint; the modeller must nevertheless 
formulate the shortage event or tail loss explicitly.

Overall, Xpress-SP features meaningful abstractions and represents a
step forward compared to its predecessors. However, it also displays clear
limitations: the syntax is cumbersome and even our simple inventory model is far from 
readable; additionally, it remains unclear why the objective function should
default to computing an expectation; finally, commands such as \texttt{spgenexhtree}
and \texttt{xsp\_scen\_based} mix modelling with implementation/solution method 
details, thus blending different levels of abstraction.

\subsection[Stochastic OPL (2006)]{Stochastic OPL \cite{tarim2006} (2006)}

Tarim, Manandhar and Walsh \cite{tarim2006} extended OPL with stochastic variables,
chance constraints and stochastic optimisation goals. A declaration
beginning with \texttt{stoch} associates an array of random quantities
with discrete probability distributions; the language uses the convention that
the last index denotes the stage. Expression \texttt{expected} requests an expectation in the
objective. A compiler translates these constructs into conventional OPL
using scenario-tree nodes to represent the information available to each
decision.

Stochastic OPL builds on Walsh's formulation of stochastic constraint
programming \cite{walsh2002}. The later Stochastic MiniZinc extension
supplies scenario data separately and uses \texttt{::stage(n)} to assign
parameters and variables to stages. Its \texttt{::expected} annotates
the solve item rather than acting as an operator inside the objective
expression \cite[Section~3.1]{rendl2014minizinc}. This puts
Stochastic MiniZinc closer to the annotation-based designs of AIMMS and
GAMS EMP than to Stochastic OPL, which embeds expectation in expressions.

Listing~\ref{lst:stochastic-opl-lot-sizing} applies the published syntax
to the running lot-sizing instance. Each angle-bracketed list gives a
period's possible demands and their probabilities. This is the paper's
notation for independent random quantities: periods 2 and 3 each have
two equally likely outcomes, while the other periods have singleton
distributions. The resulting distribution has the same four paths,
each of probability $0.25$, as the earlier formulations.

Stochastic OPL adopts the following decision-stage convention: 
decisions at stage $t$ precede the observation of the
stochastic variables indexed by $t$. In our case, this matches the running example
for production and setup: their period-$t$ values are indexed by $t$.
Inventory uses a shifted index instead: \texttt{inventory[t]} is stock
available before period $t$, and \texttt{inventory[t+1]} is its closing
stock. Stage 6 contains only terminal inventory, after the last demand
observation. This stock-state indexing follows the additional terminal
stage in the portfolio example presented in the paper's Appendix.

\begin{lstlisting}[style=stochasticopl,firstline=6,lastline=40,caption={Demand, decision, objective and constraint declarations in Stochastic OPL (excerpt; full source in Listing~\ref{lst:stochastic-opl-lot-sizing-full})},label={lst:stochastic-opl-lot-sizing}]
int initialInventory = 0;
float setupCost[Periods] = [100, 90, 110, 80, 95];
float unitCost[Periods] = [4.0, 4.2, 3.8, 4.1, 3.9];
float holdingCost[Periods] = [0.5, 0.6, 0.4, 0.7, 0.5];
int productionBound[Periods] = [90, 70, 55, 30, 20];

stoch int demand[Periods] = [
  <20 (1.0)>,
  <15 (0.5), 10 (0.5)>,
  <25 (0.5), 20 (0.5)>,
  <10 (1.0)>,
  <20 (1.0)>
];

// Production precedes demand; inventory[t+1] is period-t closing stock.
var int+ production[Periods] in 0..maxint;
var int+ inventory[Stages] in 0..maxint;
var int setup[Periods] in 0..1;


minimize expected(
  sum(t in Periods) (
    setupCost[t]*setup[t] +
    unitCost[t]*production[t] +
    holdingCost[t]*inventory[t+1]
  )
)
subject to {
  inventory[1] = initialInventory;

  forall(t in Periods) {
    inventory[t] + production[t] - demand[t] = inventory[t+1];
    production[t] <= productionBound[t]*setup[t];
    setup[t] <= production[t];
  };
\end{lstlisting}

The inventory equations and setup links are hard constraints, so they
hold in every scenario. Nonnegative integer inventory therefore excludes
shortages without introducing a chance constraint. The upper setup link
uses the same deterministic maximum-demand bounds as the other
formulations. The compiler supplies
the scenario expansion and nonanticipativity structure, while
\texttt{expected} supplies the probability-weighted objective.

This approach differs from Xpress-SP. There, minimising \texttt{TotalCost} 
implicitly means minimising its expected value; here the objective states the
expectation explicitly. In this sense, Stochastic OPL
makes uncertainty part of the modelling vocabulary: discrete random
variables, including conditional distributions; \texttt{prob} constraints
for chance requirements; and objectives built on expectation or on risk 
measures. The \texttt{mv} operator defines a mean-risk objective that uses
mean absolute deviation from the expected objective value as a surrogate for
standard deviation. The \texttt{spread} operator gives the difference between
the highest and lowest scenario values; \texttt{downside} and \texttt{upside}
give the minimum and maximum scenario values, respectively. Expectation can
also appear inside constraints.
In the paper's mean--risk formulation, a deviation variable $K$ captures
the absolute difference between an uncertain cost $Q$ and
\texttt{expected(Q)}, so that the objective can penalise the expected
absolute deviation from the mean.

While models are compact and readable, Stochastic OPL also has limits.
The \texttt{mv} operator is a surrogate for the Markowitz mean--variance
model, rather than a direct variance measure.
The information structure is encoded through indexing: a stochastic array 
must have the stage as its last index, so the modeller must decide how 
each quantity is indexed relative to the stage at which it is observed. 
The different indexing of production and inventory in the lot-sizing 
listing shows this burden.
Finally, the language does not remove the dependence on scenarios. The
compiler expands a model into a conventional scenario-based OPL 
formulation with node-indexed variables, probability-weighted 
expressions and reified constraints. 
Stochastic OPL thus decouples the problem description from its 
reformulation, but its implemented solution route remains scenario-based.

\subsection[AIMMS (2006)]{AIMMS \cite{bisschop2006aimms} (2006)}

AIMMS 3.7 added scenario-based generation for linear and mixed-integer
linear models \cite{bisschop2006aimms}. Constraints and cost
expressions retain their deterministic form. The \texttt{Stochastic}
property marks the uncertain parameters and scenario-dependent variables,
and the \texttt{Stage} attribute assigns each such variable to a decision
stage. These annotations tell AIMMS how to use the scenario data \cite{aimmsstochastic}.

Listing~\ref{lst:aimms-stochastic-lot-sizing} shows what the modeller must
supply for the lot-sizing example. Production and setup for period $t$
belong to stage $t$, and closing inventory belongs to stage $t+1$. The
modeller enumerates four demand paths, assigns their probabilities, and
constructs a map that groups paths by the observations available at each
stage.

\begin{lstlisting}[style=aimms,firstline=106,lastline=135,caption={Scenario grouping and model generation in AIMMS (excerpt; full source in Listing~\ref{lst:aimms-stochastic-lot-sizing-full})},label={lst:aimms-stochastic-lot-sizing}]
    Procedure MainExecution {
        Body: {
            AllStochasticScenarios := AllStochasticScenarios
                + {'hh', 'hl', 'lh', 'll'};
                
            Scenarios := {'hh', 'hl', 'lh', 'll'};

            Demand.Stochastic(s,t) := Demand(t);
            Demand.Stochastic('lh','2') := 10;
            Demand.Stochastic('ll','2') := 10;
            Demand.Stochastic('hl','3') := 20;
            Demand.Stochastic('ll','3') := 20;

            ! Group scenarios by the demand observed at each stage.
            ScenarioTreeMap(s,k) := s;
            ScenarioTreeMap(s,k) | Ord(k) <= 2 := 'hh';
            ScenarioTreeMap(s,'3') :=
                if s = 'hh' or s = 'hl' then 'hh' else 'lh' endif;

            StochasticProgram := GMP::Instance::GenerateStochasticProgram(
                LotSizing, AllStochasticParameters, AllStochasticVariables,
                Scenarios, ScenarioProbability, ScenarioTreeMap, "Expected");
            
            if not GMP::Instance::Solve(StochasticProgram) then
                raise error "Could not solve the stochastic lot-sizing model.";
            endif;
            
            ExpectedCost := TotalCost.Stochastic('Expected');
            
            display ExpectedCost;
\end{lstlisting}

Like in Stochastic OPL, in AIMMS the modeller does not need to add scenario 
indices to the decision variables or write non-anticipativity constraints explicitly. 
The \texttt{Stage} attribute also separates
the decision stage from the period index. Unlike in Stochastic OPL, closing
inventory can keep its period index even though AIMMS assigns it to the next
stage.

The main limitation is that the AIMMS generator takes the scenario tree as
input. Xpress-SP can generate these paths from independent demand
distributions. AIMMS offers a separate module that can build the tree, but
the modeller must supply model-specific callbacks \cite{aimmsstochastic}.
The listing defines the paths and sets \texttt{ScenarioTreeMap} directly.
This is error-prone: if the map splits the paths by period~2 demand one stage too early, it lets
period~2 production depend on demand that has not yet been observed.

The expected-cost objective is also implicit. The generator weights the 
scenario costs, but the objective declaration names only \texttt{TotalCost}.
The modeller selects \texttt{"Expected"} in the generation call, so the 
choice is explicit but is made outside the objective expression. 
In Stochastic OPL, \texttt{expected} makes the same choice in the objective itself.

AIMMS used to, but no longer provides its dedicated stochastic Benders algorithm. 
It can still use CPLEX's Benders algorithm on the generated deterministic equivalent.

Finally, the syntax is cumbersome. Even a simple indexed cost parameter needs
a declaration block that specifies its index domain and initial data. The
listing mixes declarative equations with imperative code in
\texttt{MainExecution}. That procedure first assigns a default representative
to each path, then overwrites it for earlier stages before generating and
solving the model. The reader must therefore follow the order of assignments
to recover the information structure, which is stated alongside the calls
that generate and solve the deterministic equivalent.

\subsection[SAMPL (2009) and StAMPL (2009)]{SAMPL (2009) \cite{ctr0903} and StAMPL (2009) \cite{Fourer:2009:SFM:1538318.1538324}}

Several efforts have been made to extend AMPL \cite{fourer1990} in order to accommodate stochastic modelling \cite{citeulike:1037691,ctr0903}. In \cite{ctr0903}, we find that the authors have been
inspired by SMPS and developed an extension of AMPL, called SAMPL, in stochastic information are ``overlaid'' 
on an underling deterministic model. In particular, the authors distinguish between scenario based recourse problems, in which
the decision maker explicitly provides a scenario tree to describe stochastic information; 
and distribution based recourse problems, in which stochastic information are supplied in terms of decision stages and 
probability distributions for the random parameters. In SAMPL, the modeller supplies
scenario data separately from the core model. A separate limitation is the linear scope of the original framework. For example, a Markowitz mean--variance objective
\cite{citeulike:571949} cannot be expressed directly because the portfolio variance is quadratic in the decision variables.
However, despite these limitations and the fact that the proposed language only considers stochastic linear programs, SAMPL proceeds in the right direction by allowing considerable flexibility to the modeller and by reducing as much as possible assumptions that are driven by the requirements of existing solvers. 
The SAMPL constructs proposed in \cite{ctr0903} address scenario-based
models. The authors leave the direct use of probability distributions
for future work, noting that dependence across stages requires conditional
distributions. The paper does not document dedicated chance-constraint syntax
for SAMPL.
In \cite{zverovich} the author extended the approach in \cite{ctr0903} to accommodate value at risk and conditional value at risk constraints as well as robust optimisation strategies. These approaches present drawbacks comparable to \cite{ctr0903}. Finally, StAMPL introduced in \cite{Fourer:2009:SFM:1538318.1538324} proposed an extension of AMPL which is based on a simple observation: every multistage stochastic programming problem with recourse contains a filtration process. StAMPL exploits the functional description of this process, provided by the user, to dynamically construct a multistage deterministic equivalent model of the stochastic program. This approach has been clearly inspired by how problems are modelled and solved in dynamic programming.\footnote{\texttt{jsdp} \cite{rossi2022jsdp} is a cognate library, also inspired by the same paradigm, which solves stochastic dynamic programs by recursion.}

Listings~\ref{lst:sampl-lot-sizing-model} and~\ref{lst:sampl-lot-sizing-data}
adapt the published syntax to the running lot-sizing instance. In the
\texttt{bundles} declaration, each pair gives an information stage and
the smallest scenario number that passes through the corresponding node.
All four paths share a node at stages~1 and~2. At stage~3, the observation
of period-2 demand separates paths~1--2 from paths~3--4. At stage~4,
the observation of period-3 demand separates all four paths. Demand is
indexed by its observation stage: \texttt{demand[t+1,s]} is period-$t$
demand on path $s$. The \texttt{stage} suffix places production and
setup at stage $t$ and closing inventory at stage $t+1$. This lets closing
inventory respond to current demand without letting production do so.
The listings were not run in the historical SPInE/SAMPL system, as this
is not available anymore.

\begin{lstlisting}[style=model,firstline=4,lastline=35,caption={Scenario bundles and decision stages in SAMPL (excerpt; full source in Listing~\ref{lst:sampl-lot-sizing-model-full})},label={lst:sampl-lot-sizing-model}]
tree DemandTree := bundles {
    (1,1),
    (2,1),
    (3,1), (3,3),
    (4,1), (4,2), (4,3), (4,4),
    (5,1), (5,2), (5,3), (5,4),
    (6,1), (6,2), (6,3), (6,4) };

param initialInventory := 0;
param setupCost{Periods} >= 0;
param unitCost{Periods} >= 0;
param holdingCost{Periods} >= 0;
param productionBound{Periods} >= 0;
random param demand{ClosingStages, Scenarios} >= 0;
probability param probabilityWeight{Scenarios} := 1/card(Scenarios);

suffix stage IN;
var production{t in Periods, Scenarios} integer >= 0, suffix stage t;
var setup{t in Periods, Scenarios} binary, suffix stage t;
var inventory{t in Periods, Scenarios} integer >= 0, suffix stage t+1;

minimize ExpectedCost:
    sum{s in Scenarios} probabilityWeight[s] * sum{t in Periods} (
        setupCost[t]*setup[t,s] + unitCost[t]*production[t,s]
        + holdingCost[t]*inventory[t,s]);

subject to Balance{t in Periods, s in Scenarios}:
    (if t = 1 then initialInventory else inventory[t-1,s])
    + production[t,s] - demand[t+1,s] = inventory[t,s];

subject to SetupUpper{t in Periods, s in Scenarios}:
    production[t,s] <= productionBound[t]*setup[t,s];
\end{lstlisting}

\begin{lstlisting}[style=model,caption={Costs, bounds and demand data for the SAMPL model},label={lst:sampl-lot-sizing-data}]
param: setupCost unitCost holdingCost productionBound :=
    1       100      4.0         0.5              90
    2        90      4.2         0.6              70
    3       110      3.8         0.4              55
    4        80      4.1         0.7              30
    5        95      3.9         0.5              20;

# Each entry gives the observation stage, scenario and demand.
random param demand :=
    2 1 20    2 2 20    2 3 20    2 4 20
    3 1 15    3 2 15    3 3 10    3 4 10
    4 1 25    4 2 20    4 3 25    4 4 20
    5 1 10    5 2 10    5 3 10    5 4 10
    6 1 20    6 2 20    6 3 20    6 4 20;
\end{lstlisting}

Compared with SMPS, SAMPL keeps the inventory balance and setup links
in algebraic form. Compared with scenario-indexed OPL, it removes the
explicit nonanticipativity constraints, but it keeps scenario indices
in the variables and constraints. The modeller must also keep the tree,
decision stages and demand table consistent. For example, moving the
first split from stage~3 to stage~2 would let period-2 production depend
on demand that has not yet been observed. The listing enumerates four
paths even though two independent demand distributions suffice to
describe them, as the Xpress-SP and Stochastic OPL listings show.

Unlike AIMMS and Xpress-SP, the SAMPL formulation gives the probability
weights explicitly in the objective. The reader can see which costs are
averaged, but the model must express the average as a sum over paths.
Stochastic OPL instead lets the modeller state that operation directly
with \texttt{expected}.

\subsection[SML (2009)]{SML \cite{colombo2009sml} (2009)}

The Structure-conveying Modelling Language (SML) extends AMPL with blocks
for defining submodels \cite{colombo2009sml}. In a stochastic block, the
modeller can reuse a declaration across stages and refer to decisions made
at earlier stages. The scenario tree is supplied as data, so the modeller
can change the tree without rewriting the model.

Listing~\ref{lst:sml-lot-sizing-model} places production and setup at
stage~$t$, before demand is observed at stage~$t+1$. The inventory balance
then uses \texttt{ancestor(1)} to read stock and production from the parent
node. When demand branches, each demand outcome has its own inventory 
balance constraint, but both constraints use the production decision 
made at the parent node.
Listing~\ref{lst:sml-lot-sizing-data} gives the demand at each node, its
parent and its conditional probability.

\begin{lstlisting}[style=model,firstline=24,lastline=39,caption={Stage blocks and inventory balance in SML (excerpt; full source in Listing~\ref{lst:sml-lot-sizing-model-full})},label={lst:sml-lot-sizing-model}]
    stages {1..T}: {
        var production integer >= 0;
        var setup binary;
        subject to SetupUpper: production <= productionBound[t] * setup;
        subject to SetupLower: setup <= production;
    }

    stages {2..T+1}: {
        subject to Balance:
            inv = ancestor(1).inv + ancestor(1).production - demand[n];
        # Charge the previous period's costs here. SML weights each node's term.
        minimize ExpectedCost:
            setupCost[t-1] * ancestor(1).setup
            + unitCost[t-1] * ancestor(1).production
            + holdingCost[t-1] * inv;
    }
\end{lstlisting}

In the SAMPL example, production is indexed by scenario, even when
several scenarios share the same demand history. In SML, those scenarios
share a production variable at their common node. To make a variable
independent of demand history altogether, the modeller can mark it
\texttt{deterministic}, SML then creates one variable per stage, shared
by all nodes at that stage. 

SML processes the model through AMPL and can export the expanded 
problem as an MPS file. It provides \texttt{Exp}, an aggregation functional that computes 
the expected value across the nodes of a stage and that can be used
in constraints. Conversely, it weights the objective terms automatically by 
the probability of reaching each node. The published portfolio model
uses \texttt{Exp} in a constraint to define mean terminal wealth. 
The objective includes a quadratic variance penalty, which
is outside the the linear scope of SAMPL.

SML's stage blocks make it clear which decisions precede each demand 
observation. Even in our small example, however, the reader must 
follow parent-node references and stage offsets to connect production, 
inventory and cost within a single period. 

\subsection[LINGO (2010)]{LINGO \cite{lingo2010enhancements} (2010)}

LINGO~12 introduced a native stochastic programming solver. LINDO
Systems announced a limited beta in 2009 \cite{lingo2009beta}. By
January 2010 its release notes described multistage recourse with
distribution input \cite{lingo2010enhancements}.
LINGO adds stochastic declarations to an algebraic core model. The
modeller uses random quantities directly in equations, then assigns
revelation stages with \texttt{@SPSTGRNDV} and decision stages with
\texttt{@SPSTGVAR}. LINGO supports both finite outcome tables and
parametric distributions \cite{lingostochastic}. Its stochastic solver
uses a deterministic equivalent for mixed-integer models. It also
supports Benders decomposition for large linear stochastic models
\cite{lingosolvers}.

Listing~\ref{lst:lingo-lot-sizing-model} shows how LINGO assigns stages and
declares random demands in our stochastic lot-sizing example. Two \texttt{@SPDISTTABLE} declarations give the
independent distributions of demands \texttt{D2} and \texttt{D3}.
LINGO combines them into four equiprobable paths. The five operating
periods need only three information stages: stage~0 precedes either
uncertain demand, stage~1 follows period-2 demand, and stage~2 follows
period-3 demand. Period-2 production and setup are thus assigned to
stage~0, but its closing inventory is assigned to stage~1. LINGO
shares decisions across paths with the same history at the assigned
stage; the modeller does not need to supply locking equalities.

\begin{lstlisting}[style=model,language=LINGO,firstline=41,lastline=51,caption={Decision stages and demand distributions in LINGO (excerpt; full source in Listing~\ref{lst:lingo-lot-sizing-model-full})},label={lst:lingo-lot-sizing-model}]
! Start a new stage after observing demand in period 2 and again in period 3;
@FOR(PERIOD(T):
  @SPSTGVAR(ORDER_STAGE(T), SETUP(T));
  @SPSTGVAR(ORDER_STAGE(T), PRODUCTION(T));
  @SPSTGVAR(STOCK_STAGE(T), INVENTORY(T));
);

@SPSTGRNDV(1, D2);
@SPSTGRNDV(2, D3);
@SPDISTTABLE(OUTCOME_D2, D2, PROBABILITY);
@SPDISTTABLE(OUTCOME_D3, D3, PROBABILITY);
\end{lstlisting}

LINGO minimises expected cost even though 
this is not stated explicitly in the objective expression. The stage declarations are
in the same file as the equations, but the reader must still compare
the stage arrays with the revelation stages to check decision timing.

The LINDO API provides a separate programmatic interface. It can load
and solve an SMPS triple using \texttt{LSreadSMPSFile} and
\texttt{LSsolveSP}, respectively \cite{lindoapistochastic}. This route
uses the same overlay as SMPS: the core gives the nominal matrix, the
time file assigns stages to rows and columns, and the stochastic file
adds scenario changes and probabilities. The API can
also load the core, stage assignments and scenarios directly from code,
without writing the three files.

\subsection[PySP (2012)]{PySP \cite{pysp} (2012)}

PySP is an open-source extension of Pyomo for modelling and solving
scenario-based stochastic programs \cite{pysp}. The modeller writes a
reference model for one realisation of the uncertain data and supplies a
scenario tree. The tree specifies the probabilities and identifies which
decision variables must agree across scenarios with the same history.
PySP can assemble and solve the extensive form or apply Progressive
Hedging \cite{rockafellar1991}. For mixed-integer problems, PySP uses
Progressive Hedging as a heuristic.

Listing~\ref{lst:pysp-lot-sizing-model} builds one Pyomo instance for
each demand path. Listing~\ref{lst:pysp-lot-sizing-tree} places production
and setup for period $t$ at stage $t$, and closing inventory at stage
$t+1$. The tree branches at stages~3 and~4, after demand for periods~2
and~3 is observed, respectively. PySP uses the tree to enforce
nonanticipativity and to weight the costs of the four paths.

\begin{lstlisting}[style=model,firstline=39,lastline=50,caption={PySP variable assignments by stage (excerpt; full source in Listing~\ref{lst:pysp-lot-sizing-tree-full})},label={lst:pysp-lot-sizing-tree}]
set Scenarios := hh hl lh ll ;
param ScenarioLeafNode := hh n6hh hl n6hl lh n6lh ll n6ll ;

set StageVariables[S1] := production[1] setup[1] ;
set StageVariables[S2] := production[2] setup[2] inventory[1] ;
set StageVariables[S3] := production[3] setup[3] inventory[2] ;
set StageVariables[S4] := production[4] setup[4] inventory[3] ;
set StageVariables[S5] := production[5] setup[5] inventory[4] ;
set StageVariables[S6] := inventory[5] ;

param StageCost := S1 stage_cost[1] S2 stage_cost[2] S3 stage_cost[3]
                   S4 stage_cost[4] S5 stage_cost[5] S6 stage_cost[6] ;
\end{lstlisting}

Like SMPS, PySP separates the reference model from the information
structure, but it keeps the equations in algebraic form. PySP can build
the scenario tree from data or from Python code. In the PySP example, the modeller
enumerates four demand paths and specifies when they diverge. The
Stochastic OPL example instead declares the two independent demand
distributions and lets the system construct the paths.

The PySP formulation is also more verbose than Stochastic OPL. 
The tree file names every node, even where demand is deterministic, and assigns individual
variable indices to stages. The reference model mixes declarative
constraints with Python control flow: one conditional handles the
initial inventory balance, and others assemble the costs for each
stage. To check when a period's holding cost enters the objective,
the reader must follow those branches and match their indices to the
stage declarations in the tree file.

Finally, the \texttt{mpi-sppy} framework, introduced in 2020, provides parallel solution
methods for large scenario-based stochastic programs \cite{knueven2020}.
The modeller still expresses the scenario models in Pyomo.

\subsection[GAMS EMP (2012)]{GAMS EMP \cite{gams2012emp} (2012)}

GAMS 23.8.1 added stochastic programming to Extended Mathematical Programming
(EMP) in March 2012 \cite{gams2012emp}. The modeller writes a deterministic
core model and supplies a separate \texttt{\%emp.info\%} annotation file.
The \texttt{randvar} annotations identify uncertain parameters and specify
their distributions. The \texttt{stage} annotations assign uncertain
parameters, decision variables and equations to stages \cite{gamsempstochastic}.
Unlike AIMMS, EMP puts this information outside the model declarations and
can use the annotated distributions to construct scenarios. At launch, 
the following infrastructure was in place: the
DE solver generated the deterministic equivalent, LINDO accepted stochastic
EMP models, and the EMP interface to DECIS accepted two-stage models with
linear recourse \cite{gams2012emp}.

Listing~\ref{lst:emp-lot-sizing-model} uses the same cost and inventory
equations as the deterministic GAMS model we originally presented for 
our inventory example. The \texttt{put} statements
write the annotations in Listing~\ref{lst:emp-lot-sizing-annotations}
to the file that EMP reads at solve time. Two \texttt{randvar}
declarations give the independent demand distributions for periods~2
and~3. Production and setup for period $t$ belong to stage $t$, while
its closing inventory and balance belong to stage $t+1$. Demand for
periods~2 and~3 is revealed at stages~3 and~4, respectively. DE combines
the two distributions into four paths and minimises expected cost.

\begin{lstlisting}[style=gams,caption={Demand distributions and stage assignments for the GAMS EMP model},label={lst:emp-lot-sizing-annotations}]
$onPut
randvar demand('2') discrete 0.5 10 0.5 15
randvar demand('3') discrete 0.5 20 0.5 25

stage 1 production('1') setup('1') upperLink('1') lowerLink('1')
stage 2 production('2') setup('2') upperLink('2') lowerLink('2') inventory('1') balance('1')
stage 3 production('3') setup('3') upperLink('3') lowerLink('3') inventory('2') balance('2') demand('2')
stage 4 production('4') setup('4') upperLink('4') lowerLink('4') inventory('3') balance('3') demand('3')
stage 5 production('5') setup('5') upperLink('5') lowerLink('5') inventory('4') balance('4')
stage 6 inventory('5') balance('5') totalCost objective
$offPut
\end{lstlisting}

Unlike the PySP example, EMP does not require the modeller to enumerate
the demand paths or name the nodes of the tree. The annotations are
shorter, but they still repeat the indices of variables and equations
from the core model. For example, to check that period-2 production
cannot use period-2 demand, the reader must compare the stage assigned
to \texttt{production('2')} with the stage assigned to
\texttt{demand('2')}. The objective equation also gives the cost of a
single path: the expectation comes from the EMP solve, not from an
expectation operator in the equation as in Stochastic OPL.

On the plus side, the inventory equations remain declarative, but the same listing also
contains commands that write the annotation file and a dictionary that
maps solver output to GAMS parameters. For example, \texttt{demand}
enters the balance equation, while \texttt{scenarioDemand} only stores
the demand values returned for each path. The reader must decode the
dictionary to distinguish model inputs from reported results; in turn, this affects
model readability and makes it difficult to see which declarations affect the optimisation.

\subsection[RSOME (2020)]{RSOME \cite{chen2020rsome,chen2023rsome} (2020)}

RSOME is a Python library with an algebraic modelling API for optimisation under
uncertainty \cite{chen2020rsome,chen2023rsome}. Its distributionally
robust interface lets the modeller specify an ambiguity set: the set
of distributions against which the model is evaluated. If the set
contains only one distribution, minimising the worst-case expected
cost reduces to minimising expected cost under that distribution.

Listing~\ref{lst:rsome-lot-sizing-model} fixes each of the four demand
paths in our numerical example and assigns it probability $0.25$. To express nonanticipativity,
RSOME lets a variable share one value across a group of scenarios. The
listing groups paths by observed demand: production and setup in
period $t$ use the history through period $t-1$, while closing inventory
also uses period-$t$ demand. This keeps the integer production,
inventory variables and the binary setup decisions without restricting
them to affine functions of demand. RSOME reformulates the model as a
mixed-integer linear program, which can be solved with HiGHS.

\begin{lstlisting}[style=model,language=Python,firstline=16,lastline=38,caption={Decisions grouped by observed demand in RSOME (excerpt; full source in Listing~\ref{lst:rsome-lot-sizing-model-full})},label={lst:rsome-lot-sizing-model}]
def adapt_to_history(variable, periods_seen):
    events: dict[tuple[int, ...], list[str]] = {}
    for scenario, path in DEMAND.items():
        events.setdefault(path[:periods_seen], []).append(scenario)
    for event in events.values():
        variable.adapt(event)

def lot_sizing():
    model = dro.Model(list(DEMAND))
    periods = range(len(PRODUCTION_BOUND))
    demand = model.rvar(len(periods), name="demand")
    distribution = model.ambiguity()
    distribution.probset(model.p == 0.25)
    for scenario, path in DEMAND.items():
        distribution[scenario].suppset(demand == np.array(path))

    production = [model.dvar(vtype="I", name=f"production_{t + 1}") for t in periods]
    inventory = [model.dvar(vtype="I", name=f"inventory_{t + 1}") for t in periods]
    setup = [model.dvar(vtype="B", name=f"setup_{t + 1}") for t in periods]
    for t in periods:
        adapt_to_history(production[t], t)
        adapt_to_history(setup[t], t)
        adapt_to_history(inventory[t], t + 1)
\end{lstlisting}

Unlike PySP, this formulation does not list tree nodes or assign
variables to them. Unlike GAMS EMP, it still enumerates the complete
demand paths. The inventory equations remain algebraic, but the decision
timing is expressed in Python: the reader must compare the prefix
lengths passed to \texttt{adapt\_to\_history} to see why closing inventory
can use a demand observation that production cannot. The expectation
operator \texttt{E} is visible in the objective, but the reader must
check the probability and support declarations to see why
\texttt{minsup} is risk-neutral in this example.

RSOME provides algebraic notation, but it is not a standalone
declarative AML. Python makes it easy to generate model components and
reuse code, but it also mixes the formulation with the instructions
that build it. The reader cannot verify the model from its equations
alone; e.g. a change to the routine that groups scenarios can
change which decisions share information without changing a single
constraint in the listing.

\subsection[SDDP.jl (2021)]{SDDP.jl \cite{dowson2021} (2021)}

SDDP.jl is a Julia package for multistage stochastic optimisation built
on JuMP \cite{dowson2021}. The modeller defines a policy graph. Each
node contains a subproblem, and state variables carry information from
one node to the next. The algorithm samples paths through the graph and
uses cuts to approximate the expected future cost. It is appealing as it does not need to
build the full scenario tree to train a policy.

Listing~\ref{lst:sddp-lot-sizing-model} uses a chain of six nodes. The
state passed to the next node is the stock available before demand is
observed. At node $t+1$, the model subtracts period-$t$ demand and
charges holding cost on the remaining stock. It then selects production
for period $t+1$, if there is one. The stock sent to the next node must
cover its largest possible demand, since the model does not allow
shortages. Both production and stock remain integer, and setup remains
binary. The two nontrivial demand distributions are specified locally at
nodes~3 and~4 rather than as four complete paths.

\begin{lstlisting}[style=model,firstline=14,lastline=35,caption={Stock state and demand at each SDDP.jl node (excerpt; full source in Listing~\ref{lst:sddp-lot-sizing-model-full})},label={lst:sddp-lot-sizing-model}]
        @variable(node, stock >= 0, Int, SDDP.State, initial_value = 0)
        @variable(node, demand)
        SDDP.parameterize(node, DEMAND[s]) do observed
            fix(demand, observed)
        end

        @expression(node, closing, stock.in - demand)
        holding = s == 1 ? 0.0 : HOLDING_COST[s - 1] * closing

        if s <= length(PRODUCTION_BOUND)
            @variable(node, production >= 0, Int)
            @variable(node, setup, Bin)
            @constraint(node, setup <= production)
            @constraint(node, production <= PRODUCTION_BOUND[s] * setup)
            @constraint(node, stock.out == closing + production)
            # Ensure that the next node can meet demand before it can produce.
            @constraint(node, stock.out >= maximum(DEMAND[s + 1]))
            @stageobjective(node, holding + UNIT_COST[s] * production + SETUP_COST[s] * setup)
        else
            @constraint(node, stock.out == closing)
            @stageobjective(node, holding)
        end
\end{lstlisting}

Unlike GAMS EMP, the listing does not repeat variable and equation
indices in a separate stage file. The definition of each node keeps
the demand and balance equations together. However, the reader must
follow Julia control flow to distinguish the production nodes from the
terminal node and infer the information timing from the use of
\texttt{stock.in} and \texttt{stock.out}. In particular, the state is not
closing inventory: the next node calculates closing inventory only
after it receives demand.

The more important limitation is that SDDP training is a heuristic for
this mixed-integer model. The fixed setup charge makes the production
cost nonconvex: zero production incurs no setup charge, while any
positive production incurs the full charge. The model represents this
choice with a binary variable and also requires integer production and
stock. The convergence guarantees of classical SDDP for convex models
do not apply here. After 100 training iterations with HiGHS, the policy
was feasible on all four demand paths and had an expected cost of
$589.750$. Recall that the optimal policy cost is $556.625$, hence
the trained policy we obtained is not optimal.

\subsection[StochasticPrograms.jl (2022)]{StochasticPrograms.jl \cite{biel2022} (2022)}

StochasticPrograms.jl extends JuMP with macros for stochastic
programming \cite{biel2022}. A \texttt{@stage} block groups equations,
decisions and uncertain parameters. The modeller can instantiate the
same model with a finite list of scenarios or use a sampler to build a
sample-average approximation \cite{Kleywegt2002-sv}. The package also provides distributed
implementations of the L-shaped \cite{van_slyke1969-qb} and Progressive 
Hedging \cite{rockafellar1991} methods.

The syntax permits more than two stage blocks, but the package's
\href{https://martinbiel.github.io/StochasticPrograms.jl/dev/manual/model/}{manual}
notes that most internal tools and solvers support only two stages.
For our running example, in version 0.6.4, a three-stage test failed to 
generate the deterministic equivalent when the last stage referred to a decision from the second.
Listing~\ref{lst:stochasticprograms-lot-sizing-model} therefore uses two
blocks without changing the information available to each decision.
The first block declares a common production and setup plan for
periods~1 and~2, and one period-3 plan for each possible value of
period-2 demand. The second block selects the matching period-3 plan
and allows production and setup in periods~4 and~5 to depend on the
full path. The balance equations determine closing inventory from
production and realised demand, so inventory cannot depend on later
observations. The GNU Linear Programming Kit (GLPK) \cite{gnu-glpk}
can be used to solve the resulting deterministic equivalent model.

\begin{lstlisting}[style=model,firstline=11,lastline=35,caption={Decision blocks in StochasticPrograms.jl (excerpt; full source in Listing~\ref{lst:stochasticprograms-lot-sizing-model-full})},label={lst:stochasticprograms-lot-sizing-model}]
    @stage 1 begin
        @decision(model, early_production[1:2] >= 0, Int)
        @decision(model, early_setup[1:2], Bin)
        @decision(model, production_3[DEMAND_2] >= 0, Int)
        @decision(model, setup_3[DEMAND_2], Bin)

        @constraint(model, [t in 1:2], early_setup[t] <= early_production[t])
        @constraint(model, [t in 1:2], early_production[t] <= PRODUCTION_BOUND[t] * early_setup[t])
        @constraint(model, [d in DEMAND_2], setup_3[d] <= production_3[d])
        @constraint(model, [d in DEMAND_2], production_3[d] <= PRODUCTION_BOUND[3] * setup_3[d])
        @objective(model, Min, sum(SETUP_COST[t] * early_setup[t] +
            UNIT_COST[t] * early_production[t] for t in 1:2))
    end

    @stage 2 begin
        @uncertain demand_2 demand_3
        @recourse(model, late_production[4:5] >= 0, Int)
        @recourse(model, late_setup[4:5], Bin)
        @recourse(model, inventory[1:5] >= 0, Int)

        demand = (20, demand_2, demand_3, 10, 20)
        production = (early_production[1], early_production[2], production_3[demand_2],
            late_production[4], late_production[5])
        @constraint(model, inventory[1] == production[1] - demand[1])
        @constraint(model, [t in 2:5], inventory[t] == inventory[t-1] + production[t] - demand[t])
\end{lstlisting}

The stage macros differentiate shared decisions and
scenario-specific recourse actions. But the two blocks no longer show
all the points at which information becomes available. In particular,
the reader must follow the demand index on \texttt{production\_3} to see
why it can depend on period-2 demand but not on period-3 demand. A
longer horizon with more demand observations would require more
history-indexed decisions in such a reformulation, which would soon 
become impractical. This forces the modeller to manually encode the information 
structure that the stage syntax is meant to offer directly.

\subsection{Further libraries for stochastic programming}

This section briefly surveys additional libraries that provide further stochastic programming modelling capabilities. 
We do not express the running example in them, since they either share abstractions already discussed or target narrower problem classes.
In sMAGIC \cite{buchanan2001}, the modeller writes each stage as a function that
contains its constraints and calls the function for the next stage. If
successive stages have the same decision structure, the function can call
itself. MSPPy \cite{ding2019msppy} also breaks the model into stages, but,
like SDDP.jl, it links subproblems through state variables. Its Python
interface supports multistage stochastic linear and integer programs and
Markov-chain models of uncertainty; it uses Gurobi to solve the subproblems.
CVXPY \cite{diamond2016cvxpy} is a modelling language for convex optimisation embedded in Python. 
For convex stochastic models, cvxstoc \cite{ali2015dcsp} extends CVXPY with
constructs for expectations, chance constraints and partial optimisation.
Partial optimisation lets the modeller use the optimal value of a recourse
problem as an expression in the enclosing model.
InfiniteOpt.jl \cite{pulsipher2021} lets the modeller declare recourse decisions as functions
over the uncertainty domain rather than as variables indexed by a finite
set of scenarios.
Finally, \texttt{jsdp} \cite{rossi2022jsdp} is a Java library
for stochastic dynamic programs. The modeller expresses the immediate
value, state transition and random outcome as lambda expressions, and
the library solves the resulting functional equation by forward or
backward recursion. 

\section{Discussion}

Tables~\ref{tab:stochastic-aml-gaps} and~\ref{tab:stochastic-aml-comparison}
summarise the results of our survey. Note that five of the six features listed in Table~\ref{tab:stochastic-aml-gaps}
directly emerge from the canonical form in Section~\ref{sec:structure_of_an_sp}, as shown below.
\begin{center}
\begin{tabularx}{\linewidth}{@{}l>{\raggedright\arraybackslash}X@{}}
\toprule
\textbf{Feature} & \textbf{Element of the canonical form} \\
\midrule
Algebraic model & Cost and constraint functions $f$, $g_i$ and $h_j$ \\
Distribution input & Probability law of $\xi$ \\
Built-in nonanticipativity & $x_t \triangleleft \mathcal{F}_t$ \\
Embedded risk/aggregation functionals & $\mathcal{R}$ and $\mathcal{R}_\ell$ \\
Chance-constraint syntax & $\mathbb{P}(c_k \leq 0) \geq p_k$ \\
\bottomrule
\end{tabularx}
\end{center}
The last one, multistage decomposition, concerns whether the
system can solve the model without assembling the full deterministic 
equivalent. The following patterns emerge.

\textbf{The information structure often lives outside the equations.}
Every approach except SMPS keeps the balance and cost equations in
algebraic form. The information structure is another matter. It sits in
an SMPS time file, a SAMPL \texttt{bundles} declaration, a PySP tree
file, a GAMS EMP annotation file, an AIMMS tree map, LINGO stage
declarations, or a Python call such as
\texttt{adapt\_to\_history}. In each case the reader must cross-check
two places to see which decisions may use which observations. Nothing in the syntax flags an error. In our AIMMS and SAMPL examples,
splitting the paths one stage too early lets period-2 production use
demand that is not yet observed. Stochastic OPL avoids a separate
declaration, but it moves the burden into indexing: the stage must be
the last index of each stochastic array, so production and inventory
need different index conventions. SML groups equations and variables by
information stage in the model. The tree comes from the data, but
the balance equation names the earlier stage it depends on.

\textbf{Uncertainty is rarely stated as a general law.} 
Xpress-SP, Stochastic OPL, GAMS EMP and LINGO take two independent demand 
distributions and build the four paths. SDDP.jl and MSPPy attach local distributions 
to stages or graph nodes, which assumes stage-wise independence or a Markov chain. 
AIMMS, SAMPL, PySP and RSOME 
need the paths to be listed, and SML takes the expanded tree as a list of 
nodes with parent links. With repeated branching, the number of paths 
grows exponentially with the horizon. Dependence is harder still. SMPS blocks can 
describe finite dependent laws, but only StochasticPrograms.jl (through a sampler), 
cvxstoc and InfiniteOpt.jl accept a general joint law. 
Expectation is also mostly implicit. It 
is a generation option in AIMMS, a property of the solve in GAMS EMP and 
LINGO, and a sum over paths in SAMPL. SML weights stochastic objectives 
automatically, but its \texttt{Exp} operator lets the modeller write an expectation 
inside a constraint. Stochastic OPL, RSOME, cvxstoc and InfiniteOpt.jl embed 
risk or aggregation operators in expressions. Chance constraints have dedicated 
syntax in Stochastic OPL and cvxstoc, but elsewhere they are annotations, 
as in extended SMPS and GAMS EMP.

\textbf{Modelling and solution are entangled.}
Xpress-SP, Stochastic OPL, AIMMS, SAMPL and GAMS EMP all generate a
deterministic equivalent. GAMS EMP can also use LINDO's nested Benders
decomposition \cite{gamsempstochastic}. SML expands the tree through AMPL submodels;
its blocks expose solver-oriented structure, even when \texttt{smlmps}
exports MPS. LINGO uses a deterministic equivalent for the mixed-integer
example, but can use decomposition for linear stochastic models.
PySP, mpi-sppy, SDDP.jl and MSPPy also offer decomposition and ask the
modeller to supply a scenario tree or a policy graph. 
In our experiment, SDDP.jl returned a feasible policy with cost
$589.750$, against an optimum of $556.625$, because the fixed setup
charge makes the problem nonconvex, and thus convergence is not guaranteed. 
StochasticPrograms.jl failed to generate the deterministic equivalent for our
three-stage model and required a two-stage reformulation.

\textbf{Computer code and models are entangled.}
PySP, RSOME, SDDP.jl and StochasticPrograms.jl are easy to extend and
to connect to data pipelines. However, they mix the formulation with the
code that builds it. A change to a scenario-grouping routine can change the
information structure without changing any constraint. When model-building 
code defines the information structure, a compiler cannot tell from the 
equations alone whether a decision uses an observation that has not yet 
been revealed.

\textbf{Availability.}
StAMPL, Xpress-SP, SAMPL, Stochastic OPL and SML are no longer available. 
Running the original models requires access to the historical software. 
PySP was split out of Pyomo in February 2021. Its source remains available 
separately, but Pyomo recommends mpi-sppy for stochastic programming.

\newgeometry{hmargin=0.55in,vmargin=0.8in}
\begin{landscape}

\begin{table}
\centering
\caption{Feature coverage of the surveyed approaches. A tick indicates
documented support in a software implementation or a published input-format
specification.}
\label{tab:stochastic-aml-gaps}
\footnotesize
\newcommand{\featuretick}{\ensuremath{\checkmark}}
\begin{tabularx}{\linewidth}{@{}l*{6}{>{\centering\arraybackslash}X}@{}}
\toprule
\textbf{Approach} & \textbf{Algebraic model} & \textbf{Distribution input} &
\textbf{Built-in nonanticipativity} & \textbf{Embedded risk/aggregation functionals} &
\textbf{Chance constraint syntax} & \textbf{Multistage decomposition} \\
\midrule
SMPS                  &              & \featuretick & \featuretick &              & \featuretick &              \\[3pt]
Xpress-SP             & \featuretick & \featuretick & \featuretick &              &              &              \\[3pt]
Stochastic OPL        & \featuretick & \featuretick & \featuretick & \featuretick & \featuretick &              \\[3pt]
AIMMS                 & \featuretick &              & \featuretick &              &              &              \\[3pt]
SAMPL                 & \featuretick &              & \featuretick &              &              &              \\[3pt]
StAMPL                & \featuretick &              & \featuretick &              &              &              \\[3pt]
SML                   & \featuretick &              & \featuretick & \featuretick &              &              \\[3pt]
LINGO                 & \featuretick & \featuretick & \featuretick &              & \featuretick & \featuretick \\[3pt]
PySP                  & \featuretick &              & \featuretick &              &              & \featuretick \\[3pt]
GAMS EMP              & \featuretick & \featuretick & \featuretick &              & \featuretick & \featuretick \\[3pt]
mpi-sppy              & \featuretick &              & \featuretick &              &              & \featuretick \\[3pt]
RSOME                 & \featuretick &              & \featuretick & \featuretick &              &              \\[3pt]
SDDP.jl               & \featuretick & \featuretick & \featuretick &              &              & \featuretick \\[3pt]
StochasticPrograms.jl & \featuretick & \featuretick & \featuretick &              &              &              \\
\midrule
sMAGIC                & \featuretick &              &              &              &              &              \\[3pt]
MSPPy                 & \featuretick & \featuretick & \featuretick &              &              & \featuretick \\[3pt]
cvxstoc               & \featuretick & \featuretick &              & \featuretick & \featuretick &              \\[3pt]
InfiniteOpt.jl        & \featuretick & \featuretick & \featuretick & \featuretick &              &              \\
\bottomrule
\end{tabularx}

\medskip
\begin{minipage}{\linewidth}
\raggedright
\textit{Criteria.} An algebraic model states equations rather than matrix entries;
embedded host languages count. Distribution input accepts a probability law
or a sampler without requiring complete paths. Built-in nonanticipativity
uses a tree, stages, state or declared dependencies instead of hand-written
locking equalities. An embedded risk/aggregation functional applies an
operator such as expectation or conditional value at risk to a stochastic
expression within an objective or constraint. Implicit objective defaults,
solver annotations, hand-written scenario sums and whole-constraint
aggregation do not count.
Chance constraint syntax includes
dedicated annotations, such as those in extended SMPS and GAMS EMP
\cite{gassmann2001,gamsempstochastic}, but not a manual reformulation.
LINGO's \texttt{@SPCHANCE} applies only to models with a single decision
stage \cite{lingochance}.
Multistage decomposition can solve models with more than two stages without
assembling one full deterministic equivalent.
\end{minipage}
\end{table}

\end{landscape}
\restoregeometry

\section{Conclusions \& future steps}

We began our survey by discussing a ``canonical'' form of a stochastic program.
This form is not new; related formulations appear in the stochastic programming literature
(see, e.g., \cite[Chapter~3]{shapiro2014lectures} and \cite{rockafellarwets1976}).
The mainstream literature thus has the relevant abstraction. The problem is that
instead of leveraging it, most works only use it as a preamble to a scenario-tree
representation. In Birge \& Louveaux \cite{birge2011}, Kall \& Wallace \cite{kall1994}, the multistage problem is 
either written as a nested recursion or immediately specialised to a tree or 
a block-angular matrix. The problem with this approach is that the scenario tree, 
the nested block structure and the policy graph are representations, not abstractions.
They sit at the ground level. In our survey, we found that most stochastic AML systems
expose them in the language, so the modeller writes at the level of the target encoding.

The canonical form we initially presented, conversely, contains no tree, no scenarios, no recourse matrices.
It states the information structure once, in $\mathcal{S}$. Each element of the form maps 
one-to-one onto a language construct: \texttt{stages}, \texttt{random}, \texttt{E[...]} (and other risk operators), \texttt{P[...]}.
This canonical form is not just representation-free. {\em It is designed to be compiled.}
Giunchiglia \& Walsh's framework \cite{giunchiglia1992-lg} treats an abstraction as a 
mapping between a ground formal system and an abstract one, and classifies mappings 
by what they preserve. In this light, scenario trees, block structures and policy graphs 
are ground systems, and the canonical model is an abstraction of each of them. 
Since many encodings map onto the same model, {\em the compiler performs the 
inverse step}: it chooses one encoding, be it a deterministic equivalent, a decomposition, 
or a receding-horizon scheme. Each choice preserves different properties, with specific 
computational or approximation outcomes. 

We note that Powell \cite{powell2022reinforcement} makes a similar 
argument from the dynamic programming side. Our form is algebraic, which suits AMLs 
better, while his is state-based, which is the right level of abstraction for policy search.

Among the surveyed approaches, none operates at the ``canonical'' level of abstraction.
That is, none states the information structure, the uncertainty and the risk requirements
together, independently of the solution method
(Table~\ref{tab:stochastic-aml-gaps}). 
Stochastic OPL comes close, but its stage-as-last-index convention breaks the abstraction.
To illustrate what a language operating at the ``canonical'' level of abstraction may look like,
we will build upon PyOPL\footnote{An open source Python implementation of OPL available at \url{https://github.com/gwr3n/pyopl}.}
and provide two examples. Note that PyOPL does not yet implement these constructs.

Listing~\ref{lst:pyopl-lot-sizing} expresses the running lot-sizing example. 
Like SML and Stochastic OPL, the proposed 
syntax states stages in the model. The key difference is that \texttt{stages} 
refers to named variables, not to nodes or paths, so a compiler can 
exploit it to generate different representations.
The \texttt{stages} declaration places opening inventory,
production and setup before the observation of current demand. 
Inventory balance then gives the next period's opening stock, including the terminal
stock after the last demand. The declaration states the timing once for all
periods; equations need neither scenario indices nor explicit
nonanticipativity constraints.

\begin{lstlisting}[style=pyopl,basicstyle=\ttfamily\footnotesize,firstline=19,lastline=37,caption={Proposed syntax for stages, expected cost, and inventory balance (excerpt; full source in Listing~\ref{lst:pyopl-lot-sizing-full})},label={lst:pyopl-lot-sizing}]
// Stage structure (i.e. filtration)
stages = [<{inventory[t], production[t], setup[t]}, {demand[t]}> | t in Periods,
          <{inventory[T + 1]}, {}>];

minimize E[sum(t in Periods) (
  setupCost[t] * setup[t] +
  unitCost[t] * production[t] +
  holdingCost[t] * inventory[t + 1]
)];

subject to {
  inventory[1] == initialInventory;

  forall(t in Periods) {
    inventory[t] + production[t] - demand[t] == inventory[t + 1];
    production[t] <= productionBound[t] * setup[t];
    setup[t] <= production[t];
  }
}
\end{lstlisting}

The objective uses \texttt{E[...]} to minimise expected total cost. The data file
(Listing~\ref{lst:pyopl-lot-sizing-data}) gives the probability mass function
of demand in each period. In this instance, demands are independent across
periods, so the two periods with uncertain demand yield four equally likely
paths.

\begin{lstlisting}[style=smps,basicstyle=\ttfamily\footnotesize,caption={Data file: five-period stochastic lot-sizing instance},label={lst:pyopl-lot-sizing-data}]
T = 5;
initialInventory = 0;
setupCost = [100, 90, 110, 80, 95];
unitCost = [4.0, 4.2, 3.8, 4.1, 3.9];
holdingCost = [0.5, 0.6, 0.4, 0.7, 0.5];
productionBound = [90, 70, 55, 30, 20];

demand = [
  pmf([(20, 1.0)]),
  pmf([(15, 0.5), (10, 0.5)]),
  pmf([(25, 0.5), (20, 0.5)]),
  pmf([(10, 1.0)]),
  pmf([(20, 1.0)])
];
\end{lstlisting}

The static stochastic knapsack \cite{rossi2026knapsack} in Listing~\ref{lst:pyopl-knapsack}
has a different source of uncertainty: item weights follow a continuous, correlated normal distribution.

\begin{lstlisting}[style=pyopl,basicstyle=\ttfamily\footnotesize,firstline=2,caption={Proposed syntax: static stochastic knapsack problem},label={lst:pyopl-knapsack}]
int N = ...;
range Items = 1..N;
int value[Items] = ...;
float C = ...;
float penalty = 2;

float mu[Items] = ...;
float Sigma[Items][Items] = ...;
random float weight[Items] = ...;
dvar boolean x[Items];
dexpr float shortage = E[maxl(sum(i in Items) weight[i] * x[i] - C, 0)];
stages = [<{x[i] | i in Items}, {weight[i] | i in Items}>];

maximize sum(i in Items) value[i] * x[i] - penalty * shortage;
subject to {
  shortage >= 0;
}
\end{lstlisting}

Once more the \texttt{stages} declaration states the order of decisions and observations
directly: the selection $x$ is chosen, then the weights are observed. This is equivalent
to stating constraint $x_t \triangleleft \mathcal{F}_t$ in our canonical 
formulation of a stochastic program presented in Section~\ref{sec:structure_of_an_sp}. 

The objective maximises the total value minus a penalty on the expected overweight, which is
defined as $\mathrm{E}[\max(\sum_i w_i x_i - C, 0)]$. The model
declares the mean vector \texttt{mu} and the covariance matrix \texttt{Sigma}, but not
their values. The data file (Listing~\ref{lst:pyopl-knapsack-data}) provides the values 
and the distribution. The model does not change when its parameters change.

\begin{lstlisting}[style=smps,basicstyle=\ttfamily\footnotesize,firstline=4,lastline=10,caption={Data file: three items with correlated normal weights},label={lst:pyopl-knapsack-data}]
mu = [2, 3, 4];
Sigma = [
  [0.25, 0.10, 0.10],
  [0.10, 0.25, 0.10],
  [0.10, 0.10, 0.25]
];
weight = MultivariateNormal(mu, Sigma);
\end{lstlisting}

A scenario expansion would have to discretise a continuous, correlated
distribution and would only approximate the expectation. However, a compiler that
recognises the law does not need scenarios. For a fixed selection $x$, the total weight
$\sum_i w_i x_i$ is normal with mean $\mu^\top x$ and variance $x^\top \Sigma x$. The
expected overweight is then the normal loss function, which has a closed form. With
independent weights, the variance is linear in $x$. The compiler can then replace the loss
function by a piecewise linear approximation with a bounded error, and the
result is an MILP with no scenario tree. Correlated weights make the variance
quadratic in $x$. Rossi et al.\ \cite{rossi2026knapsack} show how to handle this case with a
quadratically constrained model. 

Different stage structures are easily stated by amending \texttt{stages}. For instance,
a dynamic stochastic knapsack can be expressed as follows:
\begin{lstlisting}[style=pyopl]
// At stage t, choose x[t] before observing weight[t].
stages = [<{x[t]}, {weight[t]}> | t in Items];
\end{lstlisting}
For multistage models, the compiler may adopt a receding-horizon scheme 
\cite{rossi2026knapsack}, or generate cuts on the fly, as in the L-shaped method 
or SDDP, where convexity permits.

Today, the solution method dictates the model: PySP asks for a scenario tree,
SDDP.jl for a policy graph, StochasticPrograms.jl for stage blocks. If a model stated
its stages, distributions and risk operators once, the compiler could choose the
route from the structure: loss-function cuts for integer recourse, piecewise
linearisation for normal weights, scenario expansion for a small tree,
decomposition for a long horizon. Deterministic AMLs already offer this solver
independence: write the model once, and let the machinery beneath it change.
Stochastic AMLs should also aim for Freuder's Holy Grail of programming:
``the user states the problem, the computer solves it'' \cite{freuder1997}.

\appendix

\section{Modelling and solution approaches surveyed}

Table~\ref{tab:stochastic-aml-comparison} summarises the modelling and solution approaches surveyed in this paper. It lists the modelling interface, the uncertainty input, the decision information and the solution route for each approach. A dash indicates that the survey does not specify the feature.

\newgeometry{hmargin=0.55in,vmargin=0.8in}
\begin{landscape}

\begin{table}
\centering
\caption{Modelling and solution approaches surveyed.}
\label{tab:stochastic-aml-comparison}
\footnotesize
\resizebox{0.85\linewidth}{!}{%
\begin{tabularx}{\linewidth}{@{}l*{4}{>{\raggedright\arraybackslash}X}@{}}
\toprule
\textbf{Approach} & \textbf{Modelling interface} & \textbf{Uncertainty input} &
\textbf{Decision information} & \textbf{Solution route} \\
\midrule
SMPS & Matrix exchange format & Scenario branches or distributions &
Row and column stages; shared history from the tree & External stochastic solver or expansion \\
\addlinespace[3pt]
Xpress-SP & Stochastic types in Mosel & Distributions for random quantities &
Stage assignments; shared decisions at tree nodes & Generates and solves the extensive form \\
\addlinespace[3pt]
Stochastic OPL & Stochastic declarations and operators in OPL & Discrete distributions, including conditional ones &
Last index sets the stage; decisions precede observation & Compiles to a node-indexed OPL model \\
\addlinespace[3pt]
AIMMS & Attributes on algebraic model declarations & Paths, probabilities and a tree map &
Variable stages and path groups in the map & Generates the deterministic equivalent \\
\addlinespace[3pt]
SAMPL & Stochastic overlay on AMPL & Scenario tree and scenario probabilities &
Stage suffixes and scenario bundles & Scenario-based deterministic equivalent \\
\addlinespace[3pt]
StAMPL & Filtration-based AMPL extension & User-defined filtration &
Filtration gives the information available at each stage & Builds a multistage deterministic equivalent \\
\addlinespace[3pt]
SML & Stochastic blocks in AMPL & Tree nodes, parent links and conditional probabilities &
Stage blocks; shared node decisions and ancestor references & Expanded model; MPS output via \texttt{smlmps} \\
\addlinespace[3pt]
LINGO & Stochastic declarations in an algebraic model & Outcome tables or parametric distributions &
Stages for decisions and random quantities; shared decisions at tree nodes & Deterministic equivalent for the example; Benders decomposition for linear models \\
\addlinespace[3pt]
PySP & Pyomo reference model plus a scenario tree & Scenario data and probabilities &
Tree links decisions that share a history & Extensive form or Progressive Hedging \\
\addlinespace[3pt]
GAMS EMP & Annotations on a deterministic GAMS model & Annotated random-variable distributions &
Stage annotations on parameters, variables and equations & Deterministic equivalent via DE in the example; nested Benders decomposition via LINDO \\
\addlinespace[3pt]
mpi-sppy & Solution framework for Pyomo scenario models & Scenario models &
Shared decisions identified at scenario-tree nodes & Extensive form or parallel decomposition \\
\addlinespace[3pt]
RSOME & Algebraic Python API & Scenarios and an ambiguity set &
Variables adapt to groups of scenarios with a shared history & Tractable reformulation; MILP in the example \\
\addlinespace[3pt]
SDDP.jl & JuMP subproblems on a policy graph & Local distributions at graph nodes &
Graph and state variables pass information between subproblems & Sampled paths and cuts approximate future cost \\
\addlinespace[3pt]
StochasticPrograms.jl & JuMP stage macros & Finite scenarios or a sampler &
Stage blocks; history indices supplement them in the example & Deterministic equivalent or decomposition \\
\midrule
sMAGIC & Recursive stage functions & --- &
Stage functions call the next stage & --- \\
\addlinespace[3pt]
MSPPy & Python stage subproblems & Stage uncertainty, including Markov chains &
State variables link stages & Decomposition with Gurobi subproblem solves \\
\addlinespace[3pt]
cvxstoc & Stochastic extension of CVXPY & Random variables for expectations and chance constraints &
Recourse via partial optimisation & --- \\
\addlinespace[3pt]
InfiniteOpt.jl & Algebraic model over infinite domains & Uncertainty domain &
Recourse variables depend on uncertain parameters & Discretisation for numerical solution \\
\bottomrule
\end{tabularx}
}%
\end{table}

\end{landscape}
\restoregeometry

\section{Full source listings}

\begin{lstlisting}[style=opl,caption={OPL single-item lot-sizing model},firstline=3,label={lst:opl-lot-sizing-model-full}]
int T = ...;                         // number of planning periods
range Periods = 1..T;

int demand[Periods] = ...;           // demand in each period
float setupCost[Periods] = ...;      // fixed cost if production is set up
float unitCost[Periods] = ...;       // variable production cost per unit
float holdingCost[Periods] = ...;    // cost per unit of ending inventory
int initialInventory = ...;          // inventory available before period 1

// Production and inventory are integer quantities; setup is a binary decision.
dvar int+ production[Periods];
dvar int+ inventory[Periods];
dvar boolean setup[Periods];

// Minimize setup, production, and end-of-period inventory costs.
minimize 
  sum(t in Periods) (
    setupCost[t] * setup[t] +
    unitCost[t] * production[t] +
    holdingCost[t] * inventory[t] );

subject to {
  // Inventory balance in the first period.
  FirstPeriodBalance:
    inventory[1] == initialInventory + production[1] - demand[1];

  // Carry inventory forward while meeting each period's demand.
  forall(t in 2..T)
    InventoryBalance:
      inventory[t] == inventory[t-1] + production[t] - demand[t];

  // Production is possible only when a setup is made. The bound is the
  // total remaining demand, since producing more cannot be useful here.
  forall(t in Periods)
    SetupProductionUpperBound:
      production[t] <= sum(k in t..T) demand[k] * setup[t];

  // A setup indicator is on only when at least one unit is produced.
  forall(t in Periods)
    SetupProductionLowerBound:
      setup[t] <= production[t];
}
\end{lstlisting}

\begin{lstlisting}[style=gams,caption={GAMS single-item lot-sizing model},label={lst:gams-lot-sizing-model-full}]
$include lot_sizing_data.gms

Alias (t, k);

Parameter remainingDemand(t);
remainingDemand(t) = sum(k$(ord(k) >= ord(t)), demand(k));

Integer Variables production(t), inventory(t);
Binary Variable setup(t);
Variable totalCost;

Equations
    Objective
    FirstPeriodBalance
    InventoryBalance(t)
    SetupProductionUpperBound(t)
    SetupProductionLowerBound(t);

Objective..
    totalCost =e= sum(t,
        setupCost(t) * setup(t)
      + unitCost(t) * production(t)
      + holdingCost(t) * inventory(t));

FirstPeriodBalance..
    inventory('1') =e= initialInventory + production('1') - demand('1');

InventoryBalance(t)$(ord(t) > 1)..
    inventory(t) =e= inventory(t-1) + production(t) - demand(t);

SetupProductionUpperBound(t)..
    production(t) =l= remainingDemand(t) * setup(t);

SetupProductionLowerBound(t)..
    setup(t) =l= production(t);

Model lot_sizing / all /;
Solve lot_sizing using mip minimizing totalCost;
\end{lstlisting}

\begin{lstlisting}[style=smps,caption={MPS single-item lot-sizing model},label={lst:mps-lot-sizing-model-full}]
NAME        
ROWS
 N  Obj     
 L  ub_0    
 L  ub_1    
 L  ub_2    
 L  ub_3    
 L  ub_4    
 L  ub_5    
 L  ub_6    
 L  ub_7    
 L  ub_8    
 L  ub_9    
 E  eq_0    
 E  eq_1    
 E  eq_2    
 E  eq_3    
 E  eq_4    
COLUMNS
    MARK0000  'MARKER'                 'INTORG'
    production_1  Obj       4
    production_1  ub_0      1
    production_1  ub_5      -1
    production_1  eq_0      -1
    production_2  Obj       4.2000000000000002
    production_2  ub_1      1
    production_2  ub_6      -1
    production_2  eq_1      -1
    production_3  Obj       3.7999999999999998
    production_3  ub_2      1
    production_3  ub_7      -1
    production_3  eq_2      -1
    production_4  Obj       4.0999999999999996
    production_4  ub_3      1
    production_4  ub_8      -1
    production_4  eq_3      -1
    production_5  Obj       3.8999999999999999
    production_5  ub_4      1
    production_5  ub_9      -1
    production_5  eq_4      -1
    inventory_1  Obj       0.5
    inventory_1  eq_0      1
    inventory_1  eq_1      -1
    inventory_2  Obj       0.59999999999999998
    inventory_2  eq_1      1
    inventory_2  eq_2      -1
    inventory_3  Obj       0.40000000000000002
    inventory_3  eq_2      1
    inventory_3  eq_3      -1
    inventory_4  Obj       0.69999999999999996
    inventory_4  eq_3      1
    inventory_4  eq_4      -1
    inventory_5  Obj       0.5
    inventory_5  eq_4      1
    setup_1   Obj       100
    setup_1   ub_0      -90
    setup_1   ub_5      1
    setup_2   Obj       90
    setup_2   ub_1      -70
    setup_2   ub_6      1
    setup_3   Obj       110
    setup_3   ub_2      -55
    setup_3   ub_7      1
    setup_4   Obj       80
    setup_4   ub_3      -30
    setup_4   ub_8      1
    setup_5   Obj       95
    setup_5   ub_4      -20
    setup_5   ub_9      1
    MARK0001  'MARKER'                 'INTEND'
RHS
    RHS_V     eq_0      -20
    RHS_V     eq_1      -15
    RHS_V     eq_2      -25
    RHS_V     eq_3      -10
    RHS_V     eq_4      -20
BOUNDS
 LI BOUND     production_1  0
 LI BOUND     production_2  0
 LI BOUND     production_3  0
 LI BOUND     production_4  0
 LI BOUND     production_5  0
 LI BOUND     inventory_1  0
 LI BOUND     inventory_2  0
 LI BOUND     inventory_3  0
 LI BOUND     inventory_4  0
 LI BOUND     inventory_5  0
 BV BOUND     setup_1 
 BV BOUND     setup_2 
 BV BOUND     setup_3 
 BV BOUND     setup_4 
 BV BOUND     setup_5 
ENDATA
\end{lstlisting}

\clearpage
\begin{lstlisting}[style=opl,caption={Scenario-indexed stochastic lot-sizing model in OPL},label={lst:opl-stochastic-lot-sizing-model-full}]
// Scenario-indexed stochastic extension of the Wagner-Whitin lot-sizing model.
tuple HistoryLink {
  int period;
  string scenario1;
  string scenario2;
}

{string} Scenarios = ...;
{HistoryLink} Linked = ...;

int T = ...;
range Periods = 1..T;

int demand[Periods][Scenarios] = ...;
float probability[Scenarios] = ...;
float setupCost[Periods] = ...;
float unitCost[Periods] = ...;
float holdingCost[Periods] = ...;
int initialInventory = ...;
int productionBound[Periods] = ...;

dvar int+ production[Periods][Scenarios];
dvar int+ inventory[Periods][Scenarios];
dvar boolean setup[Periods][Scenarios];

minimize
  sum(s in Scenarios) probability[s] *
    sum(t in Periods) (
      setupCost[t] * setup[t][s] +
      unitCost[t] * production[t][s] +
      holdingCost[t] * inventory[t][s] );

subject to {
  forall(s in Scenarios) {
    FirstPeriodBalance:
      inventory[1][s] == initialInventory + production[1][s] - demand[1][s];

    forall(t in 2..T)
      InventoryBalance:
        inventory[t][s] == inventory[t-1][s] + production[t][s] - demand[t][s];
  }

  forall(t in Periods, s in Scenarios) {
    SetupProductionUpperBound:
      production[t][s] <= productionBound[t] * setup[t][s];

    SetupProductionLowerBound:
      setup[t][s] <= production[t][s];
  }

  forall(link in Linked) {
    LockSetup:
      setup[link.period][link.scenario1] == setup[link.period][link.scenario2];

    LockProduction:
      production[link.period][link.scenario1] == production[link.period][link.scenario2];
  }
}
\end{lstlisting}

\begin{lstlisting}[style=opl,caption={Data for the scenario-indexed stochastic lot-sizing model},label={lst:opl-stochastic-lot-sizing-data}]
T = 5;
initialInventory = 0;
Scenarios = { "hh", "hl", "lh", "ll" };

// Link setup and production using pre-period history.
Linked = {
  <1, "hh", "hl">,
  <1, "hh", "lh">,
  <1, "hh", "ll">,
  <2, "hh", "hl">,
  <2, "hh", "lh">,
  <2, "hh", "ll">,
  <3, "hh", "hl">,
  <3, "lh", "ll">
};

// Maximum total remaining demand across scenarios.
productionBound = [90, 70, 55, 30, 20];

probability = [0.25, 0.25, 0.25, 0.25];

demand = [
  [20, 20, 20, 20],
  [15, 15, 10, 10],
  [25, 20, 25, 20],
  [10, 10, 10, 10],
  [20, 20, 20, 20]
];

setupCost = [100, 90, 110, 80, 95];
unitCost = [4.0, 4.2, 3.8, 4.1, 3.9];
holdingCost = [0.5, 0.6, 0.4, 0.7, 0.5];
\end{lstlisting}

\begin{lstlisting}[style=smps,caption={SMPS core file for the stochastic lot-sizing example},label={lst:smps-lot-sizing-core-full}]
NAME          LOTSIZE
ROWS
 N  COST
 L  CAP1
 L  MIN1
 E  BAL1
 L  CAP2
 L  MIN2
 E  BAL2
 L  CAP3
 L  MIN3
 E  BAL3
 L  CAP4
 L  MIN4
 E  BAL4
 L  CAP5
 L  MIN5
 E  BAL5
COLUMNS
    MARK0000  'MARKER'  'INTORG'
    X1        COST      4         BAL1      1
    X1        CAP1      1         MIN1     -1
    Y1        COST      100       CAP1     -90
    Y1        MIN1      1
    I1        COST      0.5       BAL1     -1
    I1        BAL2      1
    X2        COST      4.2       BAL2      1
    X2        CAP2      1         MIN2     -1
    Y2        COST      90        CAP2     -70
    Y2        MIN2      1
    I2        COST      0.6       BAL2     -1
    I2        BAL3      1
    X3        COST      3.8       BAL3      1
    X3        CAP3      1         MIN3     -1
    Y3        COST      110       CAP3     -55
    Y3        MIN3      1
    I3        COST      0.4       BAL3     -1
    I3        BAL4      1
    X4        COST      4.1       BAL4      1
    X4        CAP4      1         MIN4     -1
    Y4        COST      80        CAP4     -30
    Y4        MIN4      1
    I4        COST      0.7       BAL4     -1
    I4        BAL5      1
    X5        COST      3.9       BAL5      1
    X5        CAP5      1         MIN5     -1
    Y5        COST      95        CAP5     -20
    Y5        MIN5      1
    I5        COST      0.5       BAL5     -1
    MARK0001  'MARKER'  'INTEND'
RHS
    RHS       BAL1      20        BAL2      15
    RHS       BAL3      25        BAL4      10
    RHS       BAL5      20
BOUNDS
 BV BND       Y1
 BV BND       Y2
 BV BND       Y3
 BV BND       Y4
 BV BND       Y5
ENDATA
\end{lstlisting}

\begin{lstlisting}[style=mosel,caption={Xpress-SP formulation of the stochastic lot-sizing instance},label={lst:xpress-sp-lot-sizing-full}]
model "Stochastic lot sizing"
 uses "mmsp"

 declarations
  T = 5
  Periods = 1..T
  Stages = 1..T+1
  Outcomes = 1..2
  initialInventory = 0
  setupCost, unitCost, holdingCost: array(Periods) of real
  values, probabilities: array(Outcomes) of real
  randomDemand: array(2..3) of sprand
  demand: array(Periods) of sprandexp
  capacity: array(Periods) of real
  production, inventory, setup: array(Periods) of spvar
  Balance, SetupUpper, SetupLower: array(Periods) of splinctr
  TotalCost: splinctr
 end-declarations

 setupCost := [100, 90, 110, 80, 95]
 unitCost := [4.0, 4.2, 3.8, 4.1, 3.9]
 holdingCost := [0.5, 0.6, 0.4, 0.7, 0.5]

 spsetstages(Stages)
 forall(t in Periods) do
  spsetstage(production(t), t)
  spsetstage(inventory(t), t+1)
  spsetstage(setup(t), t)
  production(t) is_integer
  inventory(t) is_integer
  setup(t) is_binary
 end-do
 forall(t in 2..3) spsetstage(randomDemand(t), t+1)

 probabilities := [0.5, 0.5]
 values := [15, 10]
 spsetdist(randomDemand(2), values, probabilities)
 values := [25, 20]
 spsetdist(randomDemand(3), values, probabilities)

 demand(1) := 20
 forall(t in 2..3) demand(t) := randomDemand(t)
 demand(4) := 10
 demand(5) := 20

 ! Maximum remaining demand permits stock carried past low-demand outcomes.
 capacity := [90, 70, 55, 30, 20]

 spgenexhtree

 Balance(1) := initialInventory + production(1) - demand(1) = inventory(1)
 forall(t in 2..T)
  Balance(t) := inventory(t-1) + production(t) - demand(t) = inventory(t)
 forall(t in Periods) do
  SetupUpper(t) := production(t) <= capacity(t)*setup(t)
  SetupLower(t) := setup(t) <= production(t)
 end-do
 TotalCost := sum(t in Periods) (setupCost(t)*setup(t) +
              unitCost(t)*production(t) + holdingCost(t)*inventory(t))

 setparam("xsp_scen_based", false)
 minimize(TotalCost)
 writeln("Expected total cost: ", getobjval)
end-model
\end{lstlisting}

\begin{lstlisting}[style=stochasticopl,caption={Stochastic OPL formulation of the stochastic lot-sizing instance},label={lst:stochastic-opl-lot-sizing-full}]
// Historical Stochastic OPL syntax, following Tarim et al. (2006).
int T = 5;
range Periods [1..T];
range Stages [1..T+1];

int initialInventory = 0;
float setupCost[Periods] = [100, 90, 110, 80, 95];
float unitCost[Periods] = [4.0, 4.2, 3.8, 4.1, 3.9];
float holdingCost[Periods] = [0.5, 0.6, 0.4, 0.7, 0.5];
int productionBound[Periods] = [90, 70, 55, 30, 20];

stoch int demand[Periods] = [
  <20 (1.0)>,
  <15 (0.5), 10 (0.5)>,
  <25 (0.5), 20 (0.5)>,
  <10 (1.0)>,
  <20 (1.0)>
];

// Production precedes demand; inventory[t+1] is period-t closing stock.
var int+ production[Periods] in 0..maxint;
var int+ inventory[Stages] in 0..maxint;
var int setup[Periods] in 0..1;


minimize expected(
  sum(t in Periods) (
    setupCost[t]*setup[t] +
    unitCost[t]*production[t] +
    holdingCost[t]*inventory[t+1]
  )
)
subject to {
  inventory[1] = initialInventory;

  forall(t in Periods) {
    inventory[t] + production[t] - demand[t] = inventory[t+1];
    production[t] <= productionBound[t]*setup[t];
    setup[t] <= production[t];
  };
};
\end{lstlisting}

\begin{lstlisting}[style=aimms,caption={The stochastic lot-sizing model in AIMMS},label={lst:aimms-stochastic-lot-sizing-full}]
## ams_version=1.0

Model StochasticLotSizing {
    Set Periods {
        SubsetOf: Integers;
        Index: t;
        Property: ElementsAreNumerical;
        Definition: data {1..5};
    }
    Set Stages {
        SubsetOf: Integers;
        Index: k;
        Property: ElementsAreNumerical;
        Definition: data {1..6};
    }
    Set Scenarios {
        SubsetOf: AllStochasticScenarios;
        Index: s;
    }

    Parameter ScenarioProbability {
        IndexDomain: s;
        Definition: 0.25;
    }
    ElementParameter ScenarioTreeMap {
        IndexDomain: (s,k);
        Range: Scenarios;
    }
    Parameter SetupCost {
        IndexDomain: t;
        InitialData: data {1:100, 2:90, 3:110, 4:80, 5:95};
    }
    Parameter UnitCost {
        IndexDomain: t;
        InitialData: data {1:4.0, 2:4.2, 3:3.8, 4:4.1, 5:3.9};
    }
    Parameter HoldingCost {
        IndexDomain: t;
        InitialData: data {1:0.5, 2:0.6, 3:0.4, 4:0.7, 5:0.5};
    }
    Parameter ProductionBound {
        IndexDomain: t;
        InitialData: data {1:90, 2:70, 3:55, 4:30, 5:20};
    }
    Parameter Demand {
        IndexDomain: t;
        Property: Stochastic;
        InitialData: data {1:20, 2:15, 3:25, 4:10, 5:20};
    }
    Parameter ProductionStage {
        IndexDomain: t;
        Definition: Ord(t);
    }
    Parameter InventoryStage {
        IndexDomain: t;
        Definition: ProductionStage(t) + 1;
    }

    Variable Production {
        IndexDomain: t;
        Range: Integer;
        Property: Stochastic;
        Stage: ProductionStage(t);
    }
    Variable Setup {
        IndexDomain: t;
        Range: Binary;
        Property: Stochastic;
        Stage: ProductionStage(t);
    }
    Variable Inventory {
        IndexDomain: t;
        Range: nonnegative;
        Property: Stochastic;
        Stage: InventoryStage(t);
    }

    Constraint Balance {
        IndexDomain: t;
        Definition: Inventory(t) =
            (if Ord(t) > 1 then Inventory(t-1) else 0 endif)
            + Production(t) - Demand(t);
    }
    Constraint SetupUpper {
        IndexDomain: t;
        Definition: Production(t) <= ProductionBound(t) * Setup(t);
    }
    Constraint SetupLower {
        IndexDomain: t;
        Definition: Setup(t) <= Production(t);
    }

    Variable TotalCost {
        Definition: sum(t, SetupCost(t) * Setup(t) +
            UnitCost(t) * Production(t) + HoldingCost(t) * Inventory(t));
    }
    
    MathematicalProgram LotSizing {
        Objective: TotalCost;
        Direction: minimize;
        Type: MIP;
    }

    Parameter ExpectedCost;
    
    Procedure MainExecution {
        Body: {
            AllStochasticScenarios := AllStochasticScenarios
                + {'hh', 'hl', 'lh', 'll'};
                
            Scenarios := {'hh', 'hl', 'lh', 'll'};

            Demand.Stochastic(s,t) := Demand(t);
            Demand.Stochastic('lh','2') := 10;
            Demand.Stochastic('ll','2') := 10;
            Demand.Stochastic('hl','3') := 20;
            Demand.Stochastic('ll','3') := 20;

            ! Group scenarios by the demand observed at each stage.
            ScenarioTreeMap(s,k) := s;
            ScenarioTreeMap(s,k) | Ord(k) <= 2 := 'hh';
            ScenarioTreeMap(s,'3') :=
                if s = 'hh' or s = 'hl' then 'hh' else 'lh' endif;

            StochasticProgram := GMP::Instance::GenerateStochasticProgram(
                LotSizing, AllStochasticParameters, AllStochasticVariables,
                Scenarios, ScenarioProbability, ScenarioTreeMap, "Expected");
            
            if not GMP::Instance::Solve(StochasticProgram) then
                raise error "Could not solve the stochastic lot-sizing model.";
            endif;
            
            ExpectedCost := TotalCost.Stochastic('Expected');
            
            display ExpectedCost;
        }

        ElementParameter StochasticProgram {
            Range: AllGeneratedMathematicalPrograms;
        }
    }
}
\end{lstlisting}

\begin{lstlisting}[style=model,caption={SAMPL formulation of the stochastic lot-sizing instance},label={lst:sampl-lot-sizing-model-full}]
set Periods := 1..5;
set ClosingStages := 2..6;
scenarioset Scenarios := 1..4;
tree DemandTree := bundles {
    (1,1),
    (2,1),
    (3,1), (3,3),
    (4,1), (4,2), (4,3), (4,4),
    (5,1), (5,2), (5,3), (5,4),
    (6,1), (6,2), (6,3), (6,4) };

param initialInventory := 0;
param setupCost{Periods} >= 0;
param unitCost{Periods} >= 0;
param holdingCost{Periods} >= 0;
param productionBound{Periods} >= 0;
random param demand{ClosingStages, Scenarios} >= 0;
probability param probabilityWeight{Scenarios} := 1/card(Scenarios);

suffix stage IN;
var production{t in Periods, Scenarios} integer >= 0, suffix stage t;
var setup{t in Periods, Scenarios} binary, suffix stage t;
var inventory{t in Periods, Scenarios} integer >= 0, suffix stage t+1;

minimize ExpectedCost:
    sum{s in Scenarios} probabilityWeight[s] * sum{t in Periods} (
        setupCost[t]*setup[t,s] + unitCost[t]*production[t,s]
        + holdingCost[t]*inventory[t,s]);

subject to Balance{t in Periods, s in Scenarios}:
    (if t = 1 then initialInventory else inventory[t-1,s])
    + production[t,s] - demand[t+1,s] = inventory[t,s];

subject to SetupUpper{t in Periods, s in Scenarios}:
    production[t,s] <= productionBound[t]*setup[t,s];

subject to SetupLower{t in Periods, s in Scenarios}:
    setup[t,s] <= production[t,s];
\end{lstlisting}

\begin{lstlisting}[style=model,caption={SML formulation of the stochastic lot-sizing instance},label={lst:sml-lot-sizing-model-full}]
param T integer >= 1;
set Periods := 1..T;
set Stages ordered := 1..T+1;
set Nodes;
param conditionalProbability{Nodes} >= 0, <= 1;
param parent{Nodes} symbolic;
param demand{Nodes} integer >= 0;

param initialInventory integer >= 0;
param setupCost{Periods} >= 0;
param unitCost{Periods} >= 0;
param holdingCost{Periods} >= 0;
param productionBound{Periods} integer >= 0;

block LotSizing stochastic using (n in Nodes, conditionalProbability,
                                 parent, t in Stages): {
    # At stage t, inventory is the stock before period t demand.
    var inv integer >= 0;

    stages {1}: {
        subject to InitialStock: inv = initialInventory;
    }

    stages {1..T}: {
        var production integer >= 0;
        var setup binary;
        subject to SetupUpper: production <= productionBound[t] * setup;
        subject to SetupLower: setup <= production;
    }

    stages {2..T+1}: {
        subject to Balance:
            inv = ancestor(1).inv + ancestor(1).production - demand[n];
        # Charge the previous period's costs here. SML weights each node's term.
        minimize ExpectedCost:
            setupCost[t-1] * ancestor(1).setup
            + unitCost[t-1] * ancestor(1).production
            + holdingCost[t-1] * inv;
    }
}
\end{lstlisting}

\begin{lstlisting}[style=model,caption={Costs, bounds and scenario tree data for the SML lot-sizing model},label={lst:sml-lot-sizing-data}]
param T := 5;
param initialInventory := 0;

param: setupCost unitCost holdingCost productionBound :=
    1       100      4.0         0.5              90
    2        90      4.2         0.6              70
    3       110      3.8         0.4              55
    4        80      4.1         0.7              30
    5        95      3.9         0.5              20;

set Nodes := n1 n2 n3h n3l
    n4hh n4hl n4lh n4ll
    n5hh n5hl n5lh n5ll
    n6hh n6hl n6lh n6ll;

# Demand is observed on arrival at each node after the root.
param: parent conditionalProbability demand :=
    n1    "null"  1    0
    n2    n1      1   20
    n3h   n2      0.5 15
    n3l   n2      0.5 10
    n4hh  n3h     0.5 25
    n4hl  n3h     0.5 20
    n4lh  n3l     0.5 25
    n4ll  n3l     0.5 20
    n5hh  n4hh    1   10
    n5hl  n4hl    1   10
    n5lh  n4lh    1   10
    n5ll  n4ll    1   10
    n6hh  n5hh    1   20
    n6hl  n5hl    1   20
    n6lh  n5lh    1   20
    n6ll  n5ll    1   20;
\end{lstlisting}

\begin{lstlisting}[style=model,language=LINGO,caption={LINGO formulation of the stochastic lot-sizing instance},label={lst:lingo-lot-sizing-model-full}]
MODEL:
SETS:
  PERIOD /1..5/: SETUP_COST, UNIT_COST, HOLD_COST, CAPACITY,
                  KNOWN_DEMAND, ORDER_STAGE, STOCK_STAGE,
                  PRODUCTION, SETUP, INVENTORY;
  OUTCOME /HIGH, LOW/: PROBABILITY, OUTCOME_D2, OUTCOME_D3;
ENDSETS

DATA:
  INITIAL_STOCK = 0;
  SETUP_COST    = 100  90 110  80  95;
  UNIT_COST     = 4.0 4.2 3.8 4.1 3.9;
  HOLD_COST     = 0.5 0.6 0.4 0.7 0.5;
  CAPACITY      =  90  70  55  30  20;
  KNOWN_DEMAND  =  20   0   0  10  20;
  ORDER_STAGE   =   0   0   1   2   2;
  STOCK_STAGE   =   0   1   2   2   2;
  PROBABILITY   = 0.5 0.5;
  OUTCOME_D2    = 15 10;
  OUTCOME_D3    = 25 20;
ENDDATA

MIN = @SUM(PERIOD(T): SETUP_COST(T) * SETUP(T)
                    + UNIT_COST(T) * PRODUCTION(T)
                    + HOLD_COST(T) * INVENTORY(T));

INVENTORY(1) = INITIAL_STOCK + PRODUCTION(1) - KNOWN_DEMAND(1);
INVENTORY(2) = INVENTORY(1) + PRODUCTION(2) - D2;
INVENTORY(3) = INVENTORY(2) + PRODUCTION(3) - D3;
@FOR(PERIOD(T) | T #GT# 3:
  INVENTORY(T) = INVENTORY(T - 1) + PRODUCTION(T) - KNOWN_DEMAND(T)
);

! With setups fixed, cumulative production has integral difference bounds;
@FOR(PERIOD(T):
  SETUP(T) <= PRODUCTION(T);
  PRODUCTION(T) <= CAPACITY(T) * SETUP(T);
  @BIN(SETUP(T));
);

! Start a new stage after observing demand in period 2 and again in period 3;
@FOR(PERIOD(T):
  @SPSTGVAR(ORDER_STAGE(T), SETUP(T));
  @SPSTGVAR(ORDER_STAGE(T), PRODUCTION(T));
  @SPSTGVAR(STOCK_STAGE(T), INVENTORY(T));
);

@SPSTGRNDV(1, D2);
@SPSTGRNDV(2, D3);
@SPDISTTABLE(OUTCOME_D2, D2, PROBABILITY);
@SPDISTTABLE(OUTCOME_D3, D3, PROBABILITY);

CALC:
  @SOLVE();
  @WRITE('Solver status: ', @STATUS(), @NEWLINE(1));
  @IFC(@STATUS() #EQ# 0:
    @WRITE('scenario,probability,d2,d3,period,setup,production,inventory', @NEWLINE(1));
    EXPECTED_COST = 0;
    S = 1;
    @WHILE(S #LE# @SPNUMSCENE():
      @SPLOADSCENE(S);
      EXPECTED_COST = EXPECTED_COST + @SPPRBSCENE(S) *
        @SUM(PERIOD(T): SETUP_COST(T) * SETUP(T)
                      + UNIT_COST(T) * PRODUCTION(T)
                      + HOLD_COST(T) * INVENTORY(T));
      @FOR(PERIOD(T):
        @WRITE(@FORMAT(S, '1.0f'), ',', @FORMAT(@SPPRBSCENE(S), '4.2f'), ',',
               @FORMAT(D2, '2.0f'), ',', @FORMAT(D3, '2.0f'), ',',
               @FORMAT(T, '1.0f'), ',', @FORMAT(SETUP(T), '1.0f'), ',',
               @FORMAT(PRODUCTION(T), '9.6f'), ',', @FORMAT(INVENTORY(T), '9.6f'),
               @NEWLINE(1));
      );
      S = S + 1;
    );
    @WRITE('Expected cost: ', @FORMAT(EXPECTED_COST, '7.3f'), @NEWLINE(1));
  );
ENDCALC
END
\end{lstlisting}

\begin{lstlisting}[style=model,language=Python,caption={PySP reference model for the stochastic lot-sizing instance},label={lst:pysp-lot-sizing-model}]
import pyomo.environ as pyo


DEMAND = {
    "hh": (20, 15, 25, 10, 20),
    "hl": (20, 15, 20, 10, 20),
    "lh": (20, 10, 25, 10, 20),
    "ll": (20, 10, 20, 10, 20),
}
SETUP_COST = (100, 90, 110, 80, 95)
UNIT_COST = (4.0, 4.2, 3.8, 4.1, 3.9)
HOLDING_COST = (0.5, 0.6, 0.4, 0.7, 0.5)
PRODUCTION_BOUND = (90, 70, 55, 30, 20)


def pysp_instance_creation_callback(_scenario_tree, scenario_name, _node_names):
    demand = DEMAND[scenario_name]
    m = pyo.ConcreteModel()
    m.periods = pyo.RangeSet(1, 5)
    m.stages = pyo.RangeSet(1, 6)
    m.production = pyo.Var(m.periods, domain=pyo.NonNegativeIntegers)
    m.inventory = pyo.Var(m.periods, domain=pyo.NonNegativeIntegers)
    m.setup = pyo.Var(m.periods, domain=pyo.Binary)

    @m.Constraint(m.periods)
    def balance(m, t):
        opening = 0 if t == 1 else m.inventory[t - 1]
        return m.inventory[t] == opening + m.production[t] - demand[t - 1]

    @m.Constraint(m.periods)
    def production_limit(m, t):
        return m.production[t] <= PRODUCTION_BOUND[t - 1] * m.setup[t]

    @m.Constraint(m.periods)
    def minimum_production(m, t):
        return m.setup[t] <= m.production[t]

    @m.Expression(m.stages)
    def stage_cost(m, s):
        # Charge closing stock when demand is known, one stage after production.
        cost = 0
        if s in m.periods:
            cost += SETUP_COST[s - 1] * m.setup[s] + UNIT_COST[s - 1] * m.production[s]
        if s > 1:
            cost += HOLDING_COST[s - 2] * m.inventory[s - 1]
        return cost

    m.total_cost = pyo.Objective(expr=sum(m.stage_cost[s] for s in m.stages))
    return m
\end{lstlisting}

\begin{lstlisting}[style=model,caption={Scenario tree and stage assignments for the PySP lot-sizing model},label={lst:pysp-lot-sizing-tree-full}]
set Stages := S1 S2 S3 S4 S5 S6 ;

set Nodes := root n2 n3h n3l
             n4hh n4hl n4lh n4ll
             n5hh n5hl n5lh n5ll
             n6hh n6hl n6lh n6ll ;

param: NodeStage ConditionalProbability :=
    root S1 1
    n2   S2 1
    n3h  S3 0.5
    n3l  S3 0.5
    n4hh S4 0.5
    n4hl S4 0.5
    n4lh S4 0.5
    n4ll S4 0.5
    n5hh S5 1
    n5hl S5 1
    n5lh S5 1
    n5ll S5 1
    n6hh S6 1
    n6hl S6 1
    n6lh S6 1
    n6ll S6 1 ;

set Children[root] := n2 ;
set Children[n2]   := n3h n3l ;
set Children[n3h]  := n4hh n4hl ;
set Children[n3l]  := n4lh n4ll ;
set Children[n4hh] := n5hh ;
set Children[n4hl] := n5hl ;
set Children[n4lh] := n5lh ;
set Children[n4ll] := n5ll ;
set Children[n5hh] := n6hh ;
set Children[n5hl] := n6hl ;
set Children[n5lh] := n6lh ;
set Children[n5ll] := n6ll ;

set Scenarios := hh hl lh ll ;
param ScenarioLeafNode := hh n6hh hl n6hl lh n6lh ll n6ll ;

set StageVariables[S1] := production[1] setup[1] ;
set StageVariables[S2] := production[2] setup[2] inventory[1] ;
set StageVariables[S3] := production[3] setup[3] inventory[2] ;
set StageVariables[S4] := production[4] setup[4] inventory[3] ;
set StageVariables[S5] := production[5] setup[5] inventory[4] ;
set StageVariables[S6] := inventory[5] ;

param StageCost := S1 stage_cost[1] S2 stage_cost[2] S3 stage_cost[3]
                   S4 stage_cost[4] S5 stage_cost[5] S6 stage_cost[6] ;
\end{lstlisting}

\begin{lstlisting}[style=gams,caption={GAMS EMP core model for the stochastic lot-sizing instance},label={lst:emp-lot-sizing-model}]
$include ../GAMS/lot_sizing_data.gms

Parameter productionBound(t) /1 90, 2 70, 3 55, 4 30, 5 20/;

Integer Variables production(t), inventory(t);
Binary Variable setup(t);
Variable totalCost;

Equations objective, balance(t), upperLink(t), lowerLink(t);

objective..
    totalCost =e= sum(t, setupCost(t) * setup(t)
                       + unitCost(t) * production(t)
                       + holdingCost(t) * inventory(t));

balance(t)..
    inventory(t) =e= initialInventory$(ord(t) = 1)
                     + inventory(t-1) + production(t) - demand(t);

upperLink(t).. production(t) =l= productionBound(t) * setup(t);
lowerLink(t).. setup(t) =l= production(t);

Model lotSizing /all/;

File empInfo / '%emp.info%' /;
put empInfo;
$include emp_annotations.inc
putclose empInfo;

Set sc /s1*s4/;
Parameters
    scenarioDemand(sc,t)
    scenarioProduction(sc,t)
    scenarioInfo(sc,*) / #sc.prob 0 /;
Set dict /
    sc         .scenario. ''
    demand     .randvar . scenarioDemand
    production .level   . scenarioProduction
    ''         .opt     . scenarioInfo /;

option emp = de, optCr = 0;
solve lotSizing using emp minimizing totalCost scenario dict;
display totalCost.l, scenarioDemand, scenarioProduction, scenarioInfo;
\end{lstlisting}

\begin{lstlisting}[style=model,language=Python,caption={RSOME formulation of the stochastic lot-sizing instance},label={lst:rsome-lot-sizing-model-full}]
import numpy as np
from rsome import E, dro

DEMAND = {
    "hh": (20, 15, 25, 10, 20),
    "hl": (20, 15, 20, 10, 20),
    "lh": (20, 10, 25, 10, 20),
    "ll": (20, 10, 20, 10, 20),
}

SETUP_COST = (100, 90, 110, 80, 95)
UNIT_COST = (4.0, 4.2, 3.8, 4.1, 3.9)
HOLDING_COST = (0.5, 0.6, 0.4, 0.7, 0.5)
PRODUCTION_BOUND = (90, 70, 55, 30, 20)

def adapt_to_history(variable, periods_seen):
    events: dict[tuple[int, ...], list[str]] = {}
    for scenario, path in DEMAND.items():
        events.setdefault(path[:periods_seen], []).append(scenario)
    for event in events.values():
        variable.adapt(event)

def lot_sizing():
    model = dro.Model(list(DEMAND))
    periods = range(len(PRODUCTION_BOUND))
    demand = model.rvar(len(periods), name="demand")
    distribution = model.ambiguity()
    distribution.probset(model.p == 0.25)
    for scenario, path in DEMAND.items():
        distribution[scenario].suppset(demand == np.array(path))

    production = [model.dvar(vtype="I", name=f"production_{t + 1}") for t in periods]
    inventory = [model.dvar(vtype="I", name=f"inventory_{t + 1}") for t in periods]
    setup = [model.dvar(vtype="B", name=f"setup_{t + 1}") for t in periods]
    for t in periods:
        adapt_to_history(production[t], t)
        adapt_to_history(setup[t], t)
        adapt_to_history(inventory[t], t + 1)

    cost = sum(
        SETUP_COST[t] * setup[t]
        + UNIT_COST[t] * production[t]
        + HOLDING_COST[t] * inventory[t]
        for t in periods
    )
    model.minsup(E(cost), distribution)

    for t in periods:
        opening = 0 if t == 0 else inventory[t - 1]
        model.st(
            inventory[t] == opening + production[t] - demand[t],
            inventory[t] >= 0,
            setup[t] <= production[t],
            production[t] <= PRODUCTION_BOUND[t] * setup[t],
        )
    return model, production, inventory, setup

if __name__ == "__main__":
    model, *_ = lot_sizing()
    model.solve()
    print(f"Optimal expected cost: {model.get():.3f}")
\end{lstlisting}

\begin{lstlisting}[style=model,caption={SDDP.jl formulation of the stochastic lot-sizing instance},label={lst:sddp-lot-sizing-model-full}]
using HiGHS, JuMP, SDDP

# Each node observes the preceding period's demand before choosing production.
const DEMAND = ([0], [20], [10, 15], [20, 25], [10], [20])
const SETUP_COST = (100, 90, 110, 80, 95)
const UNIT_COST = (4.0, 4.2, 3.8, 4.1, 3.9)
const HOLDING_COST = (0.5, 0.6, 0.4, 0.7, 0.5)
const PRODUCTION_BOUND = (90, 70, 55, 30, 20)

function lot_sizing()
    return SDDP.LinearPolicyGraph(;
        stages = length(DEMAND), lower_bound = 0.0, optimizer = HiGHS.Optimizer,
    ) do node, s
        @variable(node, stock >= 0, Int, SDDP.State, initial_value = 0)
        @variable(node, demand)
        SDDP.parameterize(node, DEMAND[s]) do observed
            fix(demand, observed)
        end

        @expression(node, closing, stock.in - demand)
        holding = s == 1 ? 0.0 : HOLDING_COST[s - 1] * closing

        if s <= length(PRODUCTION_BOUND)
            @variable(node, production >= 0, Int)
            @variable(node, setup, Bin)
            @constraint(node, setup <= production)
            @constraint(node, production <= PRODUCTION_BOUND[s] * setup)
            @constraint(node, stock.out == closing + production)
            # Ensure that the next node can meet demand before it can produce.
            @constraint(node, stock.out >= maximum(DEMAND[s + 1]))
            @stageobjective(node, holding + UNIT_COST[s] * production + SETUP_COST[s] * setup)
        else
            @constraint(node, stock.out == closing)
            @stageobjective(node, holding)
        end
    end
end
\end{lstlisting}

\begin{lstlisting}[style=model,caption={StochasticPrograms.jl formulation of the stochastic lot-sizing instance},label={lst:stochasticprograms-lot-sizing-model-full}]
using GLPK, StochasticPrograms

const DEMAND_2 = (10, 15)
const DEMAND_3 = (20, 25)
const SETUP_COST = (100, 90, 110, 80, 95)
const UNIT_COST = (4.0, 4.2, 3.8, 4.1, 3.9)
const HOLDING_COST = (0.5, 0.6, 0.4, 0.7, 0.5)
const PRODUCTION_BOUND = (90, 70, 55, 30, 20)

lot_sizing = @stochastic_model begin
    @stage 1 begin
        @decision(model, early_production[1:2] >= 0, Int)
        @decision(model, early_setup[1:2], Bin)
        @decision(model, production_3[DEMAND_2] >= 0, Int)
        @decision(model, setup_3[DEMAND_2], Bin)

        @constraint(model, [t in 1:2], early_setup[t] <= early_production[t])
        @constraint(model, [t in 1:2], early_production[t] <= PRODUCTION_BOUND[t] * early_setup[t])
        @constraint(model, [d in DEMAND_2], setup_3[d] <= production_3[d])
        @constraint(model, [d in DEMAND_2], production_3[d] <= PRODUCTION_BOUND[3] * setup_3[d])
        @objective(model, Min, sum(SETUP_COST[t] * early_setup[t] +
            UNIT_COST[t] * early_production[t] for t in 1:2))
    end

    @stage 2 begin
        @uncertain demand_2 demand_3
        @recourse(model, late_production[4:5] >= 0, Int)
        @recourse(model, late_setup[4:5], Bin)
        @recourse(model, inventory[1:5] >= 0, Int)

        demand = (20, demand_2, demand_3, 10, 20)
        production = (early_production[1], early_production[2], production_3[demand_2],
            late_production[4], late_production[5])
        @constraint(model, inventory[1] == production[1] - demand[1])
        @constraint(model, [t in 2:5], inventory[t] == inventory[t-1] + production[t] - demand[t])
        @constraint(model, [t in 4:5], late_setup[t] <= late_production[t])
        @constraint(model, [t in 4:5], late_production[t] <= PRODUCTION_BOUND[t] * late_setup[t])

        @objective(model, Min, SETUP_COST[3] * setup_3[demand_2] +
            UNIT_COST[3] * production_3[demand_2] +
            sum(SETUP_COST[t] * late_setup[t] + UNIT_COST[t] * late_production[t] for t in 4:5) +
            sum(HOLDING_COST[t] * inventory[t] for t in 1:5))
    end
end

# Each combination of the two independent observations has probability 0.25.
paths = [Scenario(demand_2 = d2, demand_3 = d3, probability = 0.25)
    for d2 in DEMAND_2 for d3 in DEMAND_3]
program = instantiate(lot_sizing, paths; instantiation = Deterministic(), optimizer = GLPK.Optimizer)
optimize!(program)
termination_status(program) == MOI.OPTIMAL || error("Solve failed: $(termination_status(program))")
println("Optimal expected cost: ", objective_value(program))
\end{lstlisting}

\begin{lstlisting}[style=pyopl,basicstyle=\ttfamily\footnotesize,caption={Proposed syntax: multistage stochastic lot-sizing problem},label={lst:pyopl-lot-sizing-full}]
// Indexes and Ranges
int T = ...;
range Periods = 1..T;
range Stages = 1..(T + 1);

// Parameters
int initialInventory = ...;
float setupCost[Periods] = ...;
float unitCost[Periods] = ...;
float holdingCost[Periods] = ...;
int productionBound[Periods] = ...;
random int demand[Periods] = ...;

// Decision variables
dvar int+ production[Periods];
dvar int+ inventory[Stages];
dvar boolean setup[Periods];

// Stage structure (i.e. filtration)
stages = [<{inventory[t], production[t], setup[t]}, {demand[t]}> | t in Periods,
          <{inventory[T + 1]}, {}>];

minimize E[sum(t in Periods) (
  setupCost[t] * setup[t] +
  unitCost[t] * production[t] +
  holdingCost[t] * inventory[t + 1]
)];

subject to {
  inventory[1] == initialInventory;

  forall(t in Periods) {
    inventory[t] + production[t] - demand[t] == inventory[t + 1];
    production[t] <= productionBound[t] * setup[t];
    setup[t] <= production[t];
  }
}
\end{lstlisting}

\bibliographystyle{plain}
\bibliography{pub}	
\end{document}